\documentclass[a4paper,11pt]{article}
\usepackage[margin=25mm]{geometry}
\usepackage[T1]{fontenc}
\usepackage{mathptmx}
\usepackage{amsmath,amsthm,amssymb,mathtools,mathrsfs}
\usepackage{graphicx,booktabs}
\usepackage{cite}
\usepackage[unicode,hidelinks,bookmarksnumbered=true]{hyperref}
\hypersetup{pdftitle={Long horizon portfolio choice with two illiquid stocks under CRRA utility},pdfauthor={Junkee Jeon, Takwon Kim, Jehan Oh}}
\newtheorem{theorem}{Theorem}[section]
\newtheorem{proposition}[theorem]{Proposition}
\newtheorem{lemma}[theorem]{Lemma}
\newtheorem{corollary}[theorem]{Corollary}
\theoremstyle{remark}
\newtheorem{remark}[theorem]{Remark}
\numberwithin{equation}{section}
\allowdisplaybreaks[2]
\newcommand{\R}{\mathbb R}
\newcommand{\E}{\mathbb E}

\newcommand{\diag}{\operatorname{diag}}
\newcommand{\tr}{\operatorname{tr}}
\title{\vspace{-12mm}Long horizon portfolio choice\\ with two illiquid stocks under CRRA utility}
\author{Junkee Jeon\thanks{Department of Applied Mathematics, Kyung Hee University, Republic of Korea. Email: \texttt{junkeejeon@khu.ac.kr}}
\and Takwon Kim\thanks{School of Mathematics, Statistics and Data Science, Sungshin Women's University, Republic of Korea. Email: \texttt{takwon@sungshin.ac.kr}}
\and Jehan Oh\thanks{Department of Mathematics, Kyungpook National University, Republic of Korea. Email: \texttt{jehan.oh@knu.ac.kr}}}
\date{\vspace{-6mm}}
\begin{document}
\maketitle

\begin{abstract}
We study long horizon portfolio choice with two correlated stocks, proportional transaction costs, and power utility of liquidation wealth. For every relative risk aversion other than one, we construct a viscosity solution of the stationary Hamilton--Jacobi--Bellman equation in the form of an eigenvalue and an eigenfunction. The eigenvalue determines the optimal growth rate, and the eigenfunction is a stationary payoff that ranks initial portfolios. Under an interior condition verifiable from market parameters, which holds for small spreads if the frictionless portfolio is long in cash and both stocks, the equation has a classical solution. The stationary payoff is twice continuously differentiable with locally Lipschitz second derivatives, also at the corners of the no-trade region where two trading boundaries meet. The four trading boundaries are Lipschitz and smooth away from the corners. Across them the payoff is not three times continuously differentiable, so this smoothness cannot be improved. Normalized finite horizon values converge to a multiple of the stationary payoff, and nearly optimal holdings and cumulative orders converge to those of the unique reflected policy. Narrowing either spread strictly raises the growth rate.
\end{abstract}




\section{Introduction}
\begin{figure}[t]
\centering
\includegraphics[width=\linewidth]{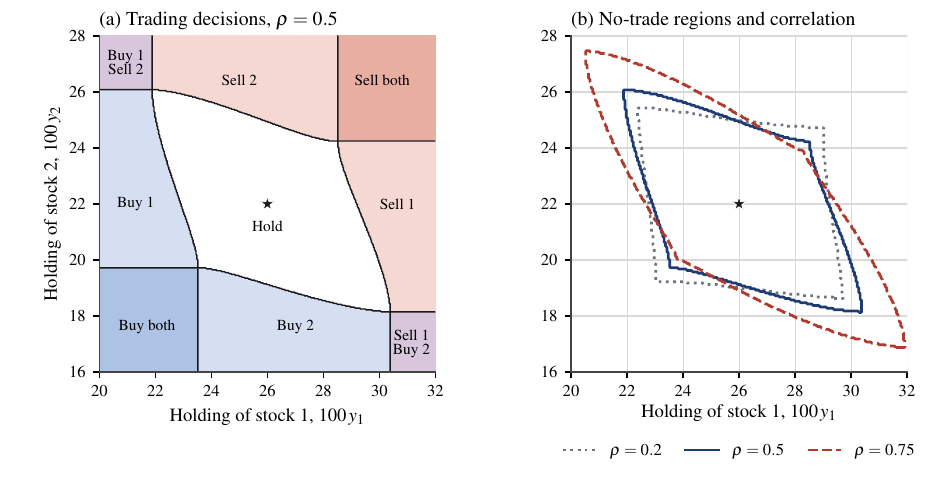}
\caption{The joint trading decision. Holdings are measured per unit of the stationary certainty equivalent. Panel (a) shows the nine decisions in the base example of Section~\ref{sec:numerics}, where both one way costs are 20 basis points, relative risk aversion is 3 and the return correlation is $\rho=0.5$. Each label gives the immediate order, and holdings that are not mentioned are left unchanged. Panel (b) varies the correlation at the same frictionless portfolio, which is marked by a star.}\label{fig:regions}
\end{figure}

In this paper, we study the portfolio choice of an agent who trades two correlated stocks with proportional transaction costs and maximizes the expected power utility of liquidation wealth at a distant horizon. With a single stock the optimal policy keeps the risky position between two constant bounds, as shown by Dumas and Luciano \cite{DL91} and Gerhold et al. \cite{GGMS14}. With two stocks the agent needs four trading thresholds, each of which depends on the position in the other stock, together with a rule for the portfolios at which both stocks are traded at once. Panel (a) of Figure~\ref{fig:regions} shows the nine resulting decisions in a base example. Three questions arise. Does the problem admit an optimal growth rate and a stationary payoff that ranks initial portfolios? How regular are the four thresholds, in particular where two of them meet? Do agents with a long but finite horizon trade as the stationary rule prescribes?

Our main contributions are threefold. First, for every pair of positive spreads, every correlation and every relative risk aversion different from one, we construct a growth rate and a concave stationary payoff that solve the multiplicative dynamic programming equation, and we show that this rate is the optimal long horizon growth rate of the certainty equivalent from every solvent endowment (Theorem~\ref{thm:main-growth}). Second, under an interior condition, which requires the no-trade region to stay away from zero holdings of cash and of either stock, we prove that the stationary payoff has a locally Lipschitz Hessian, also at the portfolios where both stocks are traded, and that the four thresholds are globally Lipschitz (Theorem~\ref{thm:geometry}). The open faces of the no-trade region are moreover real analytic, and the payoff is not three times continuously differentiable across them (Remark~\ref{rem:analytic}). The interior condition can be verified from the market parameters. It holds for all sufficiently small spreads if the frictionless agent holds positive amounts of cash and of both stocks, and we verify it by exact rational arithmetic at every numerical specification. Third, we show that the long horizon limit holds in levels. The normalized finite horizon values converge to a multiple of the unique normalized stationary payoff, a unique reflected policy attains this payoff (Theorem~\ref{thm:policy}), and the holdings together with the cumulative purchases and sales of every nearly optimal finite horizon agent converge to those of the reflected policy, uniformly in probability on fixed time windows (Theorem~\ref{thm:turnpike}).

Our results have the following economic implications.
\begin{itemize}\setlength{\itemsep}{1pt}
\item The stationary payoff prices an initial trade. The relative certainty equivalents of two endowments converge as the horizon grows. An initial order that overshoots the stationary destination has a permanent proportional wealth cost, although its effect on the annualized growth rate vanishes.
\item A narrower spread in either stock strictly raises the growth rate (Proposition~\ref{prop:spreads}). The strict gain requires an argument because the savings on any single order disappear under annualization.
\item Cheaper execution in one stock can start or stop purchases of the other stock. In the base example, halving the cost of the second stock makes the agent begin to buy the first stock at one endowment and stop buying it at another.
\item The four corners of the no-trade region carry the same exposure loss, which equals the full growth loss (Corollary~\ref{cor:ellipse}). In fraction space they lie on a common ellipse centered at the frictionless portfolio, and a larger no-trade region need not come with a larger welfare loss.
\end{itemize}

Our approach is based on the cash required to attain one unit of the stationary certainty equivalent. The two slopes of this convex function are the negative marginal prices of the stocks in units of cash, and their range is the rectangle spanned by the bid and ask prices. We show that for each price pair exactly one portfolio lies in the closed no-trade region, and that every other portfolio with the same price pair reaches it through immediate transactions at the quoted bid or ask. A comparison of the mixed curvature with the diagonal curvatures, which uses that there are only two stocks, then gives the four Lipschitz thresholds. Evaluating the coefficients of the elliptic equation at the destination of a trade extends the equation across the trading regions and yields the Lipschitz Hessian. On the stochastic side, we construct the reflected policy by attaining the stationary payoff over finite horizons. This avoids conditions on the angles at which two thresholds meet. The turnpike follows from strict concavity at interior portfolios together with the strictly positive cost of turnover.

\subsection{Related literature}
The study of portfolio choice with proportional transaction costs goes back to Magill and Constantinides \cite{MC76} and Constantinides \cite{Const86}. Davis and Norman \cite{DN90} and Shreve and Soner \cite{SS94} solve the consumption problem with one stock. Taksar et al. \cite{TKA88}, Dumas and Luciano \cite{DL91} and Gerhold et al. \cite{GGMS14} study the long run growth problem with one stock, where the policy and the growth rate are explicit up to the solution of a scalar equation. Finite horizon problems with one stock are treated by Liu and Loewenstein \cite{LL02}, Dai and Yi \cite{DY09} and Belak and Sass \cite{BS19}. With several stocks, Akian et al. \cite{AMS96,AST01} analyze the consumption problem and the growth problem with logarithmic utility by viscosity and numerical methods, Liu \cite{Liu04} obtains constant dollar bands for uncorrelated returns under constant absolute risk aversion, and Muthuraman and Kumar \cite{MK06} and Lynch and Tan \cite{LT10} compute multidimensional policies. Chen and Dai \cite{CD13} characterize the trading regions of the consumption problem with several stocks, and we use their bid and ask coordinates to isolate one active trade. Bichuch and Shreve \cite{BS13} treat two futures with small costs, and Possama\"i et al. \cite{PST15}, following Soner and Touzi \cite{ST13}, derive the multidimensional expansion for small costs. Hobson et al. \cite{HTZ19} solve a consumption problem with one liquid and one illiquid stock. The study closest to ours is Chen et al. \cite{CDJQ22}, who consider long term investment in two illiquid correlated assets under exponential utility and develop an expansion in the correlation. Under power utility, wealth normalization changes both the principal matrix and the trading directions. Our analysis works at fixed positive spreads and for any correlation.

The power criterion leads to a multiplicative dynamic programming equation whose solution is an eigenpair. Eigenvalue problems of this type appear in risk sensitive portfolio management (see Bielecki and Pliska \cite{BP00}, Fleming and Sheu \cite{FS00} and Pham \cite{Pham03}), in long run portfolio choice without frictions (see Guasoni and Robertson \cite{GR12}), in the operator approach to long term risk of Hansen and Scheinkman \cite{HS09}, and in the ergodic singular control problem of Hynd \cite{Hynd12}. Bielecki and Pliska \cite{BP00} formulate a risk sensitive problem with transaction costs by impulse controls, whereas purely proportional costs lead to singular controls here. The convergence of the early trades of finite horizon agents is related to the portfolio turnpikes of Cox and Huang \cite{CH92}, Dybvig et al. \cite{DRB99} and Guasoni et al. \cite{GKRX14}. Those results compare agents whose utilities agree asymptotically at large wealth in frictionless markets. We hold the utility fixed and compare long finite horizon policies with the solution of a stationary singular control problem, including the cumulative purchases and sales.

The regularity problem is related to singular control (see Soner and Shreve \cite{SS89}), to elliptic equations with gradient constraints (see Evans \cite{Evans79}) and to the obstacle problem (see Caffarelli \cite{Caff98}). Chen and Qian \cite{CQ26} prove third order Sobolev regularity for concave value functions of singular control problems with a constant gradient constraint, globally in dimension two. In the power utility problem the trading constraints in wealth normalized coordinates depend on the unknown and on its gradient. We work instead on the unit level of the certainty equivalent, where the constraint is a fixed rectangle and the equation becomes fully nonlinear. A companion paper \cite{JKOcons} studies the infinite horizon consumption problem with two illiquid stocks. The two papers share the unit level coordinates and the curvature comparison in two dimensions, and the short common arguments are given in both to keep each paper self-contained. The existence theory, the route to second order regularity and the results specific to each criterion are different.

The paper is organized as follows. Section~\ref{sec:model} presents the model and states the main results. Section~\ref{sec:econ} derives the economic implications and reports the numerical results. Section~\ref{sec:eigen} constructs the stationary payoff and proves the growth limit. Section~\ref{sec:proofs2} proves the regularity of the trading boundaries, the optimality of the reflected policy and the convergence results. Section~\ref{sec:conclusion} concludes.

\section{The model and main results}\label{sec:model}
\subsection{Market and investment criterion}
We consider a bank account earning the constant rate $r$ and two stocks paying no dividends. Stock $i$ has constant return drift $\alpha_i$ and volatility row $\sigma_i$ against a two dimensional standard Brownian motion $B$. The matrix $\sigma$ is invertible, and $\Sigma=\sigma\sigma^T$ is the positive definite covariance matrix of returns. Throughout, $i,j\in\{1,2\}$ unless specified otherwise. A dollar of stock $i$ at the reference price costs $h_i$ to acquire and yields $l_i$ upon sale, where
\[
 0<l_i\le1\le h_i,\qquad l_i<h_i .
\]
With cash $X$ and dollar holdings $Y_i$, the dynamics are
\begin{align*}
dX_t&=rX_t\,dt-\sum_i h_i\,dL_{i,t}+\sum_i l_i\,dM_{i,t},\\
dY_{i,t}&=\alpha_iY_{i,t}\,dt+Y_{i,t}\sum_j\sigma_{ij}\,dB_{j,t}
               +dL_{i,t}-dM_{i,t}.
\end{align*}
We use the canonical Brownian space with its usual augmented filtration. The controls $L_i,M_i$ measure cumulative purchases and sales in dollars at the reference price. They are adapted, right continuous increasing processes of locally finite variation, which start from zero at $0-$ and may include initial transfers. Rules on a fixed time interval can therefore be restarted using subsequent Brownian increments. The liquidation wealth is
\[
\mathcal W(x,y)=x+\sum_i\bigl(l_i y_i^+-h_i y_i^-\bigr).
\]
There is no consumption. Let $p=1-R$, where $R>0$ and $R\ne1$, and let $U(w)=w^p/p$. We write $\Xi=(X,Y)$ for the state, and $\Xi_{0-}=\xi=(x,y)$ for the initial state before trading, which belongs to the open solvency cone $\mathcal S=\{\mathcal W>0\}$. Borrowing and short sales are allowed subject to solvency. For a fixed horizon $T$, let $\mathcal A_T(\xi)$ consist of the controls for which the state equations are well defined, $\mathcal W(\Xi_t)\geq0$ for $0\leq t\leq T$, $\mathcal W(\Xi_T)>0$ almost surely, and $\E[\mathcal W(\Xi_T)^p]<\infty$. The value function and its certainty equivalent are
\[
V_T(\xi)=\sup_{(L,M)\in\mathcal A_T(\xi)}\E_{\xi}\bigl[U(\mathcal W(\Xi_T))\bigr],\qquad
C_T(\xi)=(pV_T(\xi))^{1/p}.
\]
For $p<0$, $pV_T$ is the infimum of the expected negative powers of liquidation wealth. Logarithmic utility is excluded because its scaling identity is additive. The optimal growth rate of the certainty equivalent is
\[
\lambda=\lim_{T\to\infty}\frac1T\log C_T(\xi)
\]
whenever the limit exists. We write $e_0=(1,0,0)$ and, for a payoff $F$ on $\mathcal S$,
\[
 \mathsf S_t F(\xi)=\sup_{\mathcal A_t(\xi)}\E_\xi F(\Xi_t),\qquad \mathsf S_0F=F .
\]
Thus $V_T=\mathsf S_T(U\circ\mathcal W)$. Let $\mathscr C$ be the class of finite concave functions on $\mathcal S$ that are homogeneous of degree $p$, nonincreasing under immediate trades and equal to $1/p$ at $e_0$.

\subsection{The growth rate and the stationary payoff}
The uncontrolled generator and the stationary equation are
\[
 \mathcal G\Phi=rx\Phi_x+\sum_i\alpha_i y_i\Phi_{y_i}
       +\frac12\sum_{i,j}\Sigma_{ij}y_i y_j\Phi_{y_i y_j},
\]
\begin{equation}\label{eq:stationary}
 \min\left\{\eta\Phi-\mathcal G\Phi,\
       \min_i(\Phi_{y_i}-l_i\Phi_x),\
       \min_i(h_i\Phi_x-\Phi_{y_i})\right\}=0\quad\text{on }\mathcal S .
\end{equation}
We use the viscosity convention that upper tests give a nonpositive minimum and lower tests give a nonnegative minimum. Let $b=\alpha-r\mathbf1$,
\[
\pi^{\rm M}=\frac1R\Sigma^{-1}b,\qquad \lambda_{\rm M}=r+\frac{b^T\Sigma^{-1}b}{2R}.
\]
Here $\pi^{\rm M}$ is the frictionless portfolio and $\lambda_{\rm M}$ is the maximum of the frictionless certainty equivalent rate $r+b^Tv-Rv^T\Sigma v/2$ over fractions $v$.

\begin{theorem}\label{thm:main-growth}
There is a pair $(\eta,\Phi)\in\R\times\mathscr C$ solving \eqref{eq:stationary} in the viscosity sense with $\mathsf S_t\Phi=e^{\eta t}\Phi$ for every $t\ge0$. For some $0<c\le C<\infty$,
\begin{equation}\label{eq:main-boundary-comparison}
 c\mathcal W^p\le p\Phi\le C\mathcal W^p.
\end{equation}
For every $\xi\in\mathcal S$ the optimal growth rate exists and satisfies
\[
 r\le \lambda=\lim_{T\to\infty}\frac1T\log C_T(\xi)=\frac{\eta}{p}\le\lambda_{\rm M}.
\]
\end{theorem}
\begin{proof}
See Section~\ref{sec:eigen-limit}.
\end{proof}

Theorem~\ref{thm:main-growth} requires no restriction on the market parameters. We call $\Phi$ a stationary payoff. The following results describe the stationary payoff and the optimal policy under an interior condition.

\subsection{An interior condition}
To state the condition before differentiability is known, we define the superdifferential by
\[
\partial^+\Phi(\xi)=\{q\in\R^3:\Phi(\zeta)\leq\Phi(\xi)+q\cdot(\zeta-\xi)
\text{ for every }\zeta\in\mathcal S\}.
\]
The continuation set defined by strict supporting gradients is
\begin{equation}\label{eq:support-continuation}
\mathcal N^+=\left\{\xi\in\mathcal S:
\begin{array}{l}
\text{some }q\in\partial^+\Phi(\xi)\text{ satisfies}\\
q_{y_i}-l_iq_x>0,\quad h_iq_x-q_{y_i}>0,\quad i=1,2
\end{array}\right\}.
\end{equation}
Fix $\nu_i\in(l_i,h_i)$ and write $w_\nu=x+\nu\cdot y>0$ on $\mathcal S$. Our interior condition is
\begin{equation}\label{eq:confinement}
\mathcal N^+_\nu:=\{\xi/w_\nu(\xi):\xi\in\mathcal N^+\}
\Subset\{\xi:w_\nu(\xi)=1,\ x>0,\ y_i>0\ (1\le i\le 2)\}.
\end{equation}
Compact containment is taken relative to the normalization plane. The condition excludes zero cash and zero holdings of either stock in the continuation set. It applies also at a portfolio with multiple supporting gradients if at least one of them is strict, and it does not depend on the choice of the marking prices $\nu$, because the normalizations are continuous inverses of one another on compact subsets of the positive orthant.

The condition can be verified from the market parameters. Let $\pi^{\rm M}_0=1-\mathbf1^T\pi^{\rm M}$. If $\pi^{\rm M}_i>0$ for $i=0,1,2$, define
\begin{equation}\label{eq:Delta-main}
 \Delta=\frac R2\min\left\{
 \frac{(\pi^{\rm M}_0)^2}{\mathbf1^T\Sigma^{-1}\mathbf1},
 \frac{(\pi^{\rm M}_1)^2}{(\Sigma^{-1})_{11}},
 \frac{(\pi^{\rm M}_2)^2}{(\Sigma^{-1})_{22}}\right\}.
\end{equation}
The inequality $\lambda>\lambda_{\rm M}-\Delta$ suffices for \eqref{eq:confinement}, and so does any feasible strategy whose growth rate exceeds the same cutoff. In particular \eqref{eq:confinement} holds for all sufficiently small spreads. Section~\ref{sec:market-confinement} proves these statements. No hypothesis on contact angles, on the curvature of the boundary or on the order of vanishing of a trading incentive is imposed.

\subsection{Trading boundaries}\label{sec:main}
We use the pair of Theorem~\ref{thm:main-growth} and define
\[
 H=(p\Phi)^{1/p},\qquad H(u(y),y)=1,\qquad K=\prod_i[-h_i,-l_i].
\]
The function $H$ is the stationary certainty equivalent, and $u(y)$ is the cash required to attain one unit of it with the stock holdings $y$. The coordinate of a portfolio $\xi$ on the unit level is $z=y/H(\xi)$, with cash $x/H(\xi)=u(z)$. At smooth points $-u_i(z)=\Phi_{y_i}(\xi)/\Phi_x(\xi)$, where $u_i=\partial_i u$. Thus $-u_i$ is the value of another dollar of stock $i$ in units of cash. A contact with the ask $h_i$ indicates a purchase and a contact with the bid $l_i$ a sale.

\begin{theorem}\label{thm:geometry}
Suppose that \eqref{eq:confinement} holds. The unit cash function $u$ is convex and has a globally Lipschitz Hessian on $\R^2$. Both $H$ and $\Phi$ belong to $C^{2,1}_{\rm loc}(\mathcal S)$, including at simultaneous contacts, and \eqref{eq:stationary} holds pointwise. The strict no-trade region $N_u=\{Du\in\operatorname{int}K\}$ is bounded and connected. The map $Du$ is a diffeomorphism from $N_u$ onto $\operatorname{int}K$ and a homeomorphism of their closures. We write $P$ for its inverse on $K$.

For each $i$ and $j\ne i$ there are globally Lipschitz functions $\beta_i^-<\beta_i^+$ on $\R$ such that
\begin{equation}\label{eq:thresholds}
 u_i(z)=-h_i\ \Longleftrightarrow\ z_i\le\beta_i^-(z_j),\qquad
 u_i(z)=-l_i\ \Longleftrightarrow\ z_i\ge\beta_i^+(z_j).
\end{equation}
The four simultaneous contacts in $\overline{N_u}$ correspond to the vertices of $K$.
\end{theorem}
\begin{proof}
See Section~\ref{sec:extend}.
\end{proof}

\begin{remark}\label{rem:analytic}
Under \eqref{eq:confinement} the four open faces of $\partial N_u$ are real analytic. At each such face $\Phi$ has separate analytic extensions from the two sides and fails to be $C^3$ across it. This refinement is not used in the sequel. Its proof combines the regularity theory of the obstacle problem with the partial Legendre transform of Kinderlehrer and Nirenberg \cite{KN77} and is given in the supplementary material. The regularity in Theorem~\ref{thm:geometry} concerns the payoff and its certainty equivalent. We do not assert differentiability of the union of the faces at a vertex.
\end{remark}

\subsection{The reflected policy and long horizon welfare}
For an initial portfolio $\xi$ with unit coordinate $z=y/H(\xi)$, define $\Pi$ component by component, using the original coordinates for both comparisons, by
\begin{equation}\label{eq:clip}
 \Pi_i(z)=\min\{\beta_i^+(z_j),\,\max\{z_i,\beta_i^-(z_j)\}\}.
\end{equation}
In particular, there is no need to recompute the second threshold after executing the first order. Let $\mathcal D=\{\xi\in\mathcal S:y/H(\xi)\in\overline{N_u}\}$. A reflected rule makes the initial purchases and sales
\begin{equation}\label{eq:orders}
 L_{i,0}=H(\xi)(\Pi_i(z)-z_i)^+,\qquad M_{i,0}=H(\xi)(z_i-\Pi_i(z))^+.
\end{equation}
It subsequently keeps $\Xi_t\in\mathcal D$ by continuous controls. With $z_t=Y_t/H(\Xi_t)$, the measure $dL_{i,t}$ is carried by $\{z_{i,t}=\beta_i^-(z_{j,t})\}$ and $dM_{i,t}$ by $\{z_{i,t}=\beta_i^+(z_{j,t})\}$ for $t>0$.

\begin{theorem}\label{thm:policy}
Suppose that \eqref{eq:confinement} holds. There is a pathwise unique adapted reflected rule with locally finite trading variation. It is admissible on every finite interval, and $e^{-\eta t}\Phi(\Xi_t)$ is a martingale with initial value $\Phi(\xi)$. Let $C_T^{\rm ref}$ denote the certainty equivalent of its liquidation wealth and let $\Lambda=\exp(K_1-\lambda)$, where $K_t$ is defined in \eqref{eq:barrier-rate}. Then
\begin{equation}\label{eq:finite-share}
 \Lambda^{-1} e^{\lambda T}H(\xi)\le C_T^{\rm ref}(\xi)
 \le C_T(\xi)\le e^{\lambda T}H(\xi).
\end{equation}
There is a constant $a\in[\Lambda^{-1},1]$ such that, locally uniformly on $\mathcal S$,
\begin{equation}\label{eq:long}
 e^{-\lambda T}C_T\longrightarrow aH,\qquad
 e^{-\eta T}V_T\longrightarrow a^p\Phi .
\end{equation}
The normalized eigenfunction of the semigroup in $\mathscr C$ is unique.
\end{theorem}
\begin{proof}
See Sections~\ref{sec:verify} and \ref{sec:limit}.
\end{proof}

The uniqueness in Theorem~\ref{thm:policy} concerns the reflected rule and the normalized payoff. The optimal annualized rate alone does not determine the policy, because an agent may make a strictly costly initial transfer and still achieve it.

\subsection{Finite horizons and the stationary rule}
A convergence result for payoffs alone need not imply convergence of the trades that generate them. Here we can follow purchases and sales separately on a common market path.

\begin{theorem}\label{thm:turnpike}
Suppose that \eqref{eq:confinement} holds and fix $\xi\in\mathcal S$. For each $T$ let $(\Xi^T,L^T,M^T)$ be any admissible portfolio and controls such that
\begin{equation}\label{eq:nearopt}
 e^{-\eta T}\big[V_T(\xi)-\E_\xi U(\mathcal W(\Xi_T^T))\big]\longrightarrow0 .
\end{equation}
This includes exact finite horizon optimizers, which exist. For every $0<\delta<h<\infty$, on the same Brownian space as the reflected policy $(\Xi^*,L^*,M^*)$,
\begin{equation}\label{eq:turnpike}
 \sup_{\delta\le t\le h}\big(|\Xi_t^T-\Xi_t^*|+|L_t^T-L_t^*|+|M_t^T-M_t^*|\big)
 \ \longrightarrow\ 0\quad\text{in probability}.
\end{equation}
If $\xi\in\mathcal D$, one may take $\delta=0$.
\end{theorem}
\begin{proof}
See Section~\ref{sec:turnpike}.
\end{proof}

Condition \eqref{eq:nearopt} controls the loss in levels. Matching only the limiting growth rate would allow a fixed initial loss. For an initial position outside $\mathcal D$, convergence of the cumulative orders at every positive time accommodates orders executed over a shrinking initial interval.

Our strategy of proving Theorems~\ref{thm:main-growth}--\ref{thm:turnpike} consists of the following steps.
\begin{itemize}\setlength{\itemsep}{0pt}
\item[(Step 1)] We establish finite horizon budget estimates and construct an eigenpair of the payoff operators $\mathsf S_t$ by a fixed point argument on the class $\mathscr C$ (Section~\ref{sec:eigen}).
\item[(Step 2)] On the unit level of the certainty equivalent, we identify the unique portfolio in the closed no-trade region for each pair of marginal prices and compare the mixed and diagonal curvatures (Sections~\ref{sec:chart}--\ref{sec:extend}).
\item[(Step 3)] We construct the reflected rule by attaining the stationary payoff and prove the long horizon limit in levels (Sections~\ref{sec:verify} and \ref{sec:limit}).
\item[(Step 4)] We combine strict concavity at interior portfolios with a bound on trading variation to obtain the convergence of holdings and cumulative orders (Section~\ref{sec:turnpike}).
\end{itemize}

\section{Economic implications and numerical results}\label{sec:econ}
In this section, we derive the economic implications of the main results and illustrate them numerically.

\subsection{An initial transaction has a limiting wealth cost}
For two endowments $\xi,\zeta$ in the same market, \eqref{eq:long} implies that
\begin{equation}\label{eq:relative}
 \lim_{T\to\infty}\frac{C_T(\zeta)}{C_T(\xi)}
        =\frac{H(\zeta)}{H(\xi)}.
\end{equation}
For example, if the agent is forced to liquidate before starting, the limiting fractional loss is $1-\mathcal W(\xi)/H(\xi)$ because $H(e_0)=1$. More generally, suppose that $\zeta$ is obtained by a transfer from $\xi$. The ratio in \eqref{eq:relative} equals one exactly when each initial order moves the unit position toward $\Pi(z)$ without passing it and the agent makes no offsetting purchases and sales. This is the equality condition proved in Section~\ref{sec:verify}. Any overshoot has a permanent proportional wealth cost even though the annualized loss tends to zero. For a policy used without knowledge of the horizon, \eqref{eq:finite-share} gives the uniform bound $\log\Lambda/T$ on the annualized shortfall of the logarithm of the certainty equivalent under the reflected rule.

The limiting price of an extra dollar of stock $i$ equals $-u_i(y/H(\xi))$. To see this, let $s_T$ be any supergradient of $V_T$ at $\xi$. Concavity places each scaled slope between the two one-sided difference quotients of $e^{-\eta T}V_T$. Taking the limit in these quotients by \eqref{eq:long} and then sending the increment to zero, we can deduce that $e^{-\eta T}s_T\to a^p D\Phi(\xi)$ and $(s_T)_{y_i}/(s_T)_x\to -u_i(y/H(\xi))$, locally uniformly over states and supporting prices. Consequently, on any compact subset of the cone over $N_u$ and for sufficiently long horizons, every nonzero immediate transfer strictly lowers the finite horizon value.

\subsection{What the four corners reveal about the cost of trading}
At a unit holding $y$ let $q=Du(y)$, $m=u(y)-y\cdot q$ and $v=-y\odot q/m$, where $\odot$ denotes componentwise multiplication. The marginal prices of the agent are $-q_i$ in cash units. If positions are marked at those prices, $m$ is total wealth and $v$ is the vector of risky fractions. Let $d=\lambda_{\rm M}-\lambda$ denote the growth loss.

\begin{corollary}\label{cor:ellipse}
Under \eqref{eq:confinement}, $d>0$. On the closed no-trade region
\begin{equation}\label{eq:shadowgap}
 d=\frac R2(v-\pi^{\rm M})^T\Sigma(v-\pi^{\rm M})+
       \frac{1}{2m}\tr(C^T D^2u(y) C),\qquad
 C=(I+yq^T/m)\diag(y)\sigma .
\end{equation}
The first term is strictly smaller than $d$ throughout $N_u$ and equal to $d$ at each of the four corners. At a corner $P(q)$, with $q$ a vertex of $K$, the original differential residual restricted to the adjacent quadrant has nonnegative derivatives in both outward coordinate directions, and at least one of them is strictly positive.
\end{corollary}
\begin{proof}
We complete the square in \eqref{eq:cash-residual} and use continuity. In $N_u$ the curvature matrix is positive definite by Proposition~\ref{prop:cash-strict} and $C$ is invertible by Lemma~\ref{lem:cash-interior}. At a corner the curvature matrix vanishes by Lemma~\ref{lem:trace} and continuity. On its quadrant the prices and $m$ stay fixed, and the original residual is the first term minus $d$. It is nonnegative and zero at the corner by \eqref{eq:strict-res}. Thus its outward derivatives are nonnegative. If both vanished, invertibility of $\diag(q)$ and $\Sigma$ would give $v=\pi^{\rm M}$, which contradicts $d>0$.
\end{proof}

We call the first term in \eqref{eq:shadowgap} the exposure loss and the second the curvature term. The four corner portfolios reveal the same growth loss, and they lie on a common ellipse in fraction space. This supplies a way to check the numerically extracted boundaries independently of how the central grid equation is evaluated.

\subsection{Strict value of a reduction in either spread}
A narrower spread improves feasible returns. A strict gain in the growth rate requires an additional argument because savings on a single order can vanish under annualization.

\begin{proposition}\label{prop:spreads}
Keep returns and preferences fixed and suppose that the original market satisfies \eqref{eq:confinement}. If $l'_i\ge l_i$ and $h'_i\le h_i$ for both stocks, with at least one strict improvement and $l'_i<h'_i$, then the new optimal growth rate satisfies $\lambda'>\lambda$.
\end{proposition}
\begin{proof}
We use primes for the cheaper market. Every original strategy can be implemented there with the same stock trades and an additional nonnegative cash balance earning $r$. The new liquidation wealth is at least as large. For positive powers admissibility follows from the new moment bound, and for negative powers from the original terminal integrability. Thus $\lambda'\ge\lambda$ by Theorem~\ref{thm:main-growth}. Take any normalized eigenfunction $\Phi'$ in the new market. The old cone is contained in the new one. The function $H'=(p\Phi')^{1/p}$ is increasing in cash by the supporting gradient argument of Proposition~\ref{prop:semigroup}. It is nonincreasing along old trades because implementing these at the improved prices leaves extra cash. Projection onto the old no-trade region shows that $H'/H$ has a strictly positive minimum $c$ on the old cone, attained on the compact closed old no-trade unit region.

Suppose that $\lambda'=\lambda$. We run the old reflected policy from a minimizer for time $h>0$. Denote its state by $\Xi$ and its implementation at the new prices by $\Xi'$. The eigenrelation, cash monotonicity, the minimum ratio and the old martingale identity imply that
\[
 \Phi'(\Xi_{0-})\ge e^{-\eta h}\E\Phi'(\Xi'_h)
 \ge e^{-\eta h}\E\Phi'(\Xi_h)
 \ge c^p e^{-\eta h}\E\Phi(\Xi_h)=\Phi'(\Xi_{0-}).
\]
The expectations are well defined by the payoff bounds and the old moment estimates. Equality and Lemma~\ref{lem:support} imply that $\Phi'=c^p\Phi$ throughout the open cone over $N_u$ by homogeneity and continuity. The marginal price ratios there must lie in the new price intervals. On the other hand, their range is the entire open old rectangle by Theorem~\ref{thm:geometry}. A strictly reduced interval makes this impossible.
\end{proof}

\subsection{Numerical method}\label{sec:numerics}
We compute the stationary policy at positive costs. Returns are in annual units. The parameters are
\[
 R=3,\qquad r=0.02,\qquad (\sqrt{\Sigma_{11}},\sqrt{\Sigma_{22}})=(0.2,0.22),
 \qquad \pi^{\rm M}=(0.26,0.22).
\]
Let $\rho=\Sigma_{12}/\sqrt{\Sigma_{11}\Sigma_{22}}$. We set $b=R\Sigma\pi^{\rm M}$ at every $\rho$ to keep the frictionless portfolio fixed. At $\rho=0.5$ the excess returns are $4.572\%$ and $4.9104\%$. Let $h_i=1+\kappa_i$ and $l_i=1-\kappa_i$, and note that all reported costs $\kappa_i$ are one way rates. The base example uses $\rho=0.5$ and $\kappa_1=\kappa_2=20$ basis points (bp), where one bp equals $10^{-4}$. Relative to the frictionless target, a one way cost of 20 bp on a position of about a quarter of wealth is small, and the resulting growth loss of about one bp per year is more than twenty times smaller than the cutoff $\Delta$ computed below.

\paragraph{Verifying the interior condition from the primitives.}
The block strategy of Section~\ref{sec:market-confinement} with blocks of four years provides a bound that uses only the primitives. Let $\zeta_i=G_i/\pi_i^{\rm M}$ for $i=0,1,2$ be the gross returns in that construction, let $J_0=\sum_i\pi_i^{\rm M}\zeta_i$ and $\bar\zeta=\prod_i\zeta_i^{\pi_i^{\rm M}}$, and denote the wealth after rebalancing by $J$. Since the cost of rebalancing is at most $(\max_i\kappa_i)J_0+J\sum_{i=1}^2\kappa_i\pi_i^{\rm M}$, it follows from \eqref{eq:block-rebalance} that $J\ge d_*J_0$ with $d_*=(1-\max_i\kappa_i)/(1+\kappa_1\pi_1^{\rm M}+\kappa_2\pi_2^{\rm M})$. Since $J_0/\bar\zeta\ge1$ and $x^2(6-8x+3x^2)-1=(x-1)^3(3x+1)$, we have
\[
 \E J^{-2}\le d_*^{-2}\,\E\left[6\bar\zeta^{-2}-8J_0\bar\zeta^{-3}+3J_0^2\bar\zeta^{-4}\right].
\]
Every term is a sum of lognormal moments of the form $\E\prod_{i=0}^2 \zeta_i^{s_i}=\exp\{4(\mu\cdot s+\bar s^T\Sigma\bar s/2)\}$, where $\bar s=(s_1,s_2)$ and $\mu=(r,\alpha_1-\Sigma_{11}/2,\alpha_2-\Sigma_{22}/2)$. We bound the exponentials by rational Taylor polynomials of degree 24 with an explicit remainder. In the base example $\Delta=26.3538$ bp, the upper bound for $\E J^{-2}$ is below $0.785$ and $e^{-8(\lambda_{\rm M}-\Delta)}>0.7947$. Thus the growth rate of the block strategy exceeds the cutoff $\lambda_{\rm M}-\Delta$. The same strict comparison holds for every market used below, including $\rho=0.75$, where the two bounds are below $0.7732$ and above $0.776$. This verifies \eqref{eq:confinement} without inferring it from a computed shape.

\paragraph{Stationary discretization.}
A scalar normalization of $H$ is immaterial for rates and physical orders. We rescale it to equal one at $(\pi_0^{\rm M},\pi^{\rm M})$ and write
\[
 u(y)=1-\mathbf1^Ty+\psi(y),\quad m=1+\psi-y\cdot D\psi,\quad
 z=y\odot(\mathbf1-D\psi)/m,\quad B=\diag(y)-yz^T .
\]
Then $\psi(\pi^{\rm M})=0$. By \eqref{eq:cash-residual} and \eqref{eq:strict-res}, the loss $d=\lambda_{\rm M}-\lambda$ solves
\begin{equation}\label{eq:scheme}
 \min\left\{\frac{B\Sigma B^T}{2m}:D^2\psi+
 \frac R2(z-\pi^{\rm M})^T\Sigma(z-\pi^{\rm M})-d,\
 \min_i(\kappa_i-|\partial_i\psi|)\right\}=0.
\end{equation}
The coordinates $y$ in the figures are holdings per unit of this rescaled certainty equivalent. Ordinary fractions of wealth at mid prices are $y/(1+\psi(y))$.

We use an odd number $N$ of nodes per axis and a square of half width $\ell$ centered at the target, with spacing $2\ell/(N-1)$. The matrix $B\Sigma B^T/(2m)$ is evaluated with centered first differences and discretized by a seven point stencil with nonnegative weights, the loss $d$ is the value of the discrete differential expression at the target, and the gradient constraint is imposed by forward and backward sweeps. An accelerated explicit iteration is run until the discrete system is solved. In an independent evaluation, the residual of the discrete complementarity system and the residual of the fixed point map without acceleration are below $10^{-11}$ in all 18 runs. Across grids with $N=61$, $121$, $241$ and $361$ at $\ell=0.06$, and $N=145$ at $\ell=0.072$, the base loss varies by less than $2.1\cdot10^{-5}$ bp, the thresholds of stock 1 at $y_2=0.22$ vary by at most $0.15$ in units of $100y_1$, and the area of the no-trade region in the coordinates $100y$ decreases from $40.72$ to $40.2233$. The growth rate stabilizes faster than the boundaries, which carry an uncertainty of the order of the mesh. A second check uses the four equalities in Corollary~\ref{cor:ellipse}. On the grid with $N=361$ the exposure losses at the four computed corners are $1.101$, $1.0914$, $1.0895$ and $1.0964$ bp, and the largest discrepancy from the central estimate is $0.0103$ bp. These diagnostics measure discrete accuracy. An error bound for the continuous problem and a proof of convergence of the accelerated scheme remain open.

\subsection{Two stocks as substitutes in rebalancing}
In the base example the annual certainty equivalent rate is $3.1236\%$, against the frictionless $3.1345\%$, and the growth loss is $1.0908$ bp. Panel (a) of Figure~\ref{fig:regions} shows the nine trading decisions. When stock 2 is near its target, the agent buys stock 1 below about $22.92$ and sells above about $29.18$ per hundred units of the rescaled certainty equivalent. When stock 2 is scarce, the two thresholds move up. At an excess holding of stock 2, they move down. Independent bands around the frictionless positions miss these decisions.

The source of substitution can be seen in the quadratic loss in \eqref{eq:scheme}. For a fixed exposure $z_2$ the minimizing first exposure is $\pi_1^{\rm M}-(\Sigma_{12}/\Sigma_{11})(z_2-\pi_2^{\rm M})$. Positive covariance makes opposite deviations partially offset. This identity describes the running loss, and the curvature term determines how the agent balances this loss against the option to wait. Along the correlations $\rho=0.2$, $0.35$, $0.5$, $0.65$ and $0.75$, the annual losses are $1.2787$, $1.1794$, $1.0908$, $1.0188$ and $0.9867$ bp, respectively. Panel (b) of Figure~\ref{fig:regions} shows that the regions rotate and stretch. Their areas first decline from $39.75$ to $38.785$ and subsequently rise to $54.16$. Thus a lower welfare loss need not coincide with a smaller region in these coordinates.

\begin{table}[t]
\centering
\caption{One way costs, annual welfare and effects across stocks. All rows use $\rho=0.5$ and $N=241$. The last two columns show the buy threshold of stock 1 at two holdings of stock 2.}\label{tab:spread}
\begin{tabular}{rrrrrr}
\toprule
$\kappa_1$ (bp)&$\kappa_2$ (bp)&Rate (\%)&Loss (bp)&$100\beta_1^-(0.17)$&$100\beta_1^-(0.27)$\\
\midrule
10 & 10 & 3.1276 & 0.6899 & 24.025 & 22.725\\
10 & 20 & 3.1256 & 0.8927 & 24.425 & 22.425\\
20 & 10 & 3.1257 & 0.8828 & 23.175 & 22.125\\
20 & 20 & 3.1236 & 1.0908 & 23.525 & 21.875\\
20 & 30 & 3.1219 & 1.2605 & 23.775 & 21.675\\
30 & 20 & 3.122 & 1.2523 & 22.925 & 21.475\\
30 & 30 & 3.1203 & 1.4246 & 23.175 & 21.275\\
\bottomrule
\end{tabular}
\end{table}

Table~\ref{tab:spread} reports the growth rate for seven cost pairs. Halving only the first cost saves about $0.198$ bp a year, and halving only the second saves $0.208$ bp. The joint saving is $0.4009$ bp, which is $0.0051$ bp less than their sum, on both the base grid and the fine grid. The interaction in welfare is small in this example. The interaction in orders is more apparent.

\subsection{Which stock is bought when execution gets cheaper?}
\begin{figure}[t]
\centering
\includegraphics[width=\linewidth]{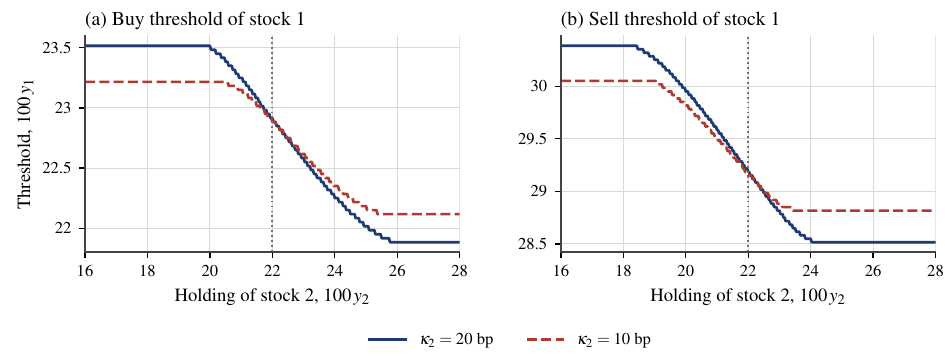}
\caption{Changing the cost of stock 2 alone. The cost of stock 1 remains 20 bp. The vertical dotted line marks the frictionless holding of stock 2. The steps reflect the grid with $N=361$.}\label{fig:spill}
\end{figure}

Figure~\ref{fig:spill} and Table~\ref{tab:spread} illustrate a change of sign. Reducing the cost of stock 2 raises the buy threshold of stock 1 when stock 2 is abundant, and lowers it when stock 2 is scarce. To compare the same physical endowments across markets, we take initial wealth one at mid prices with risky amounts $w$, solve $s[1+\psi(w/s)]=1$ by bilinear interpolation, and compute the net orders $s\Pi(w/s)-w$ using linearly interpolated thresholds. Table~\ref{tab:orders} uses the fine grid and reports orders in bp of initial wealth. Positive amounts are purchases.

\begin{table}[t]
\centering
\caption{Immediate orders for identical initial holdings before and after a cost reduction. Cash makes up the balance. The cost of stock 1 is 20 bp.}\label{tab:orders}
\begin{tabular}{rrrrr}
\toprule
$100w_1$&$100w_2$&$\kappa_2$ (bp)&Order in stock 1&Order in stock 2\\
\midrule
22 & 27 & 20 & 0 & $-92$\\
22 & 27 & 10 & 11.5 & $-148.6$\\
\addlinespace
23.35 & 17 & 20 & 16.4 & 271.4\\
23.35 & 17 & 10 & 0 & 351.5\\
\bottomrule
\end{tabular}
\end{table}

In the first portfolio the agent initially tolerates the shortfall in stock 1 because stock 2 supplies correlated exposure. Selling more of stock 2 makes buying stock 1 worthwhile. In the second portfolio both stocks are scarce. The agent can now restore more exposure through stock 2 and stops buying stock 1. Both changes of trading direction persist on the grid with $N=241$. Proposition~\ref{prop:spreads} gives a general welfare ranking, whereas the direction of the response across stocks is a numerical finding for the specified markets.

\subsection{The geometry of the growth loss}
\begin{figure}[t]
\centering
\includegraphics[width=\linewidth]{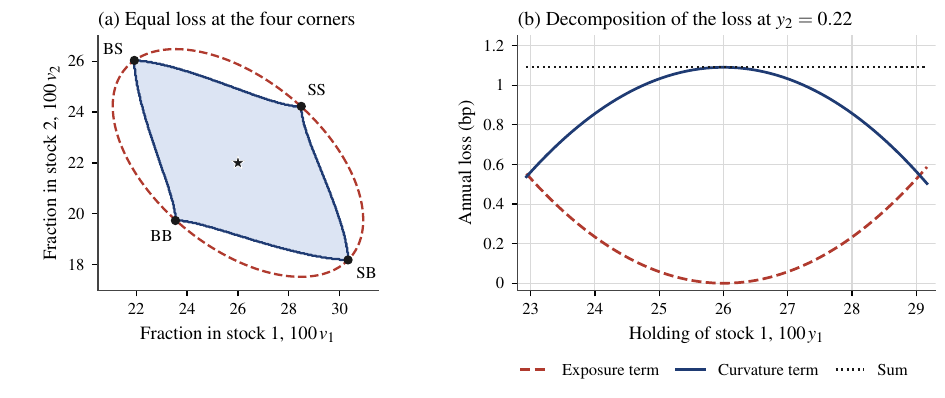}
\caption{Decomposition of the base loss on the grid with $N=361$. In panel (a), the shaded region gives the no-trade portfolios at marginal prices and the dashed ellipse is the set where the exposure loss equals $d$. Each label gives the direction of trade in stock order, B for buy and S for sell. Panel (b) fixes $y_2=0.22$ and plots the two terms in \eqref{eq:shadowgap} at the nodes of the strict region.}\label{fig:ellipse}
\end{figure}

At each corner, the exposure loss accounts for the entire growth loss. Near the target, the curvature term accounts for almost all of it. Figure~\ref{fig:ellipse} computes the two terms of \eqref{eq:shadowgap} separately from the gradient and the diffusion stencil.

\section{The stationary payoff}\label{sec:eigen}
In this section, we prove Theorem~\ref{thm:main-growth} and the sufficient conditions for \eqref{eq:confinement} stated in Section~\ref{sec:model}. The results of Sections~\ref{sec:finite}--\ref{sec:eigen-limit} do not require the positivity condition \eqref{eq:positive-merton}.

\subsection{Finite horizon estimates}\label{sec:finite}
Initial transfers are included in the finite variation controls. Let
\[
 \overline{\mathcal W}(\xi)=x+\sum_{i=1}^2(h_i y_i^+-l_i y_i^-),\qquad
 \vartheta=\sigma^T\Sigma^{-1}b .
\]
Thus $\overline{\mathcal W}(\xi)$ is the cash required to acquire the portfolio $\xi$, and we have $\overline{\mathcal W}(\xi)-\mathcal W(\xi)=\sum_{i=1}^2(h_i-l_i)|y_i|\geq0$, $\sigma\vartheta=b$ and $|\vartheta|^2=b^T\Sigma^{-1}b$. We fix $l_i<\nu_i<h_i$ and recall that $w_\nu=x+\nu\cdot y$.

\begin{proposition}\label{prop:finite-bounds}
For every $\xi\in\mathcal S$ and $T>0$, the value is finite and $0<pV_T(\xi)<\infty$. More precisely,
\begin{equation}\label{eq:finite-bounds}
\frac{\mathcal W(\xi)^p}{p}e^{prT}
\leq V_T(\xi)
\leq \frac{w_\nu(\xi)^p}{p}e^{p\lambda_{\rm M}T}.
\end{equation}
The function $V_T$ is concave and homogeneous of degree $p$ on $\mathcal S$.
\end{proposition}
\begin{proof}
Liquidating at time zero and holding cash gives the lower bound. To prove the upper bound, define
\[
Z_t=\exp\{-rt-\vartheta\cdot B_t-\tfrac12|\vartheta|^2t\}.
\]
The marked wealth $W^\nu_t=X_t+\nu\cdot Y_t$ is nonnegative along an admissible strategy, since $W^\nu_t\geq\mathcal W(X_t,Y_t)\geq0$. Its dynamics are
\begin{align*}
dW^\nu_t={}&rW^\nu_{t-}\,dt+
 \sum_i\nu_iY_{i,t-}b_i\,dt+
 \sum_{i,j}\nu_iY_{i,t-}\sigma_{ij}\,dB_{j,t}\\
 &-\sum_i(h_i-\nu_i)\,dL_{i,t}
  -\sum_i(\nu_i-l_i)\,dM_{i,t}.
\end{align*}
Since $\sigma\vartheta=b$, the product $ZW^\nu$ is a nonnegative local supermartingale. Localization and Fatou's lemma give the budget inequality
\[
\E[Z_T\mathcal W(X_T,Y_T)]\leq w_\nu(\xi).
\]
For later use, the exponential martingale with Brownian coefficient $(p/R)\vartheta$ gives, at every stopping time $\tau\leq T$,
\[
 \bigl(\E[(Z_T/Z_\tau)^{-p/R}\mid\mathcal F_\tau]\bigr)^R
 =\exp\!\left\{p\left(r+\frac{|\vartheta|^2}{2R}\right)(T-\tau)\right\}
 =e^{p\lambda_{\rm M}(T-\tau)}.
\]
Let us denote $W=\mathcal W(X_T,Y_T)>0$. If $0<p<1$, H\"older's inequality yields
\[
\E[W^p]\leq (\E[Z_TW])^p
       \bigl(\E[Z_T^{-p/R}]\bigr)^R
\leq w_\nu(\xi)^p e^{p\lambda_{\rm M}T}.
\]
If $p<0$, the exponents $R$ and $R/(-p)$ are conjugate. Applying H\"older to
$Z_T^{-p/R}=(W^p)^{1/R}(Z_TW)^{-p/R}$ gives
\[
\bigl(\E[Z_T^{-p/R}]\bigr)^R
\leq \E[W^p](\E[Z_TW])^{-p},
\]
so
\[
\E[W^p]\geq w_\nu(\xi)^p
            \bigl(\E[Z_T^{-p/R}]\bigr)^R
=w_\nu(\xi)^p e^{p\lambda_{\rm M}T}.
\]
Dividing by the negative number $p$ gives the same utility upper bound as in \eqref{eq:finite-bounds}. These bounds also give $0<pV_T<\infty$ in both cases.

Scaling a strategy and its initial portfolio by $a>0$ scales terminal wealth by $a$, and preserves admissibility. This proves $V_T(a\xi)=a^pV_T(\xi)$. For concavity, run two admissible strategies on the same Brownian space and take a convex combination of their positions and controls. The state equations are linear, and the liquidation function is concave. The mixed strategy is solvent, and the increasing concave utility of its terminal liquidation wealth is at least the corresponding convex combination of terminal utilities. For $p<0$, finiteness of its negative moment follows, for example, from $W_{\rm mix}\geq\theta W_1$ when $0<\theta<1$. For $p>0$, the budget estimate just proved bounds its positive moment. Taking strategies whose values approach the supremum proves concavity.
\end{proof}

\begin{lemma}\label{lem:liquidation-budget}
Let $\pi\in\mathcal A_T(\xi)$ and write $W_t=\mathcal W(\Xi_t)$. For every stopping time $\tau\leq T$,
\begin{equation}\label{eq:liquidation-budget}
\E[(Z_T/Z_\tau)W_T\mid\mathcal F_\tau]\leq W_\tau.
\end{equation}
Moreover, $\inf_{0\le u\le T}W_u>0$ almost surely. For $p<0$,
\begin{equation}\label{eq:prefix-negative-moment}
\E[W_T^p\mid\mathcal F_\tau]
\geq e^{p\lambda_{\rm M}(T-\tau)}W_\tau^p.
\end{equation}
The restrictions of $\pi$ to deterministic shorter horizons are admissible. The family $\{W_\tau^p:\tau\leq T\}$ is uniformly integrable when $p<0$.
\end{lemma}
\begin{proof}
Let $\ell_i(y)=l_i y^+-h_i y^-$. Its slopes lie in $[l_i,h_i]$. For $u,v\geq0$,
\[
 \ell_i(y+u-v)-\ell_i(y)\leq h_i u-l_i v,
\]
as is seen by first increasing the argument by $u$ and then decreasing it by $v$. Thus simultaneous trading jumps can only decrease liquidation wealth. For each $i$,
\[
 \frac1{\varepsilon}\int_0^t
 \mathbf1_{\{|Y_{i,u-}|<\varepsilon\}}\,d[Y_i]^c_u
 \leq\Sigma_{ii}\varepsilon t\longrightarrow0,
\]
since $d[Y_i]^c_u=\Sigma_{ii}Y_{i,u-}^2\,du$. Both one-sided occupation integrals at zero are bounded by the left side, so the two one-sided local times vanish. Subtracting the corresponding Tanaka formulas shows that the net continuous increment of $Y_i$ on its zero set vanishes as well. Choose a predictable slope $k^W_{i,t}$ equal to $\ell_i'(Y_{i,t-})$ off zero and taking a fixed value in $[l_i,h_i]$ at zero. The trading contribution to the continuous finite variation part is nonpositive, as $l_i\leq k^W_{i,t}\leq h_i$. Tanaka's formula now gives
\[
 dW_t=rW_{t-}\,dt+\sum_i k^W_{i,t}Y_{i,t-} b_i\,dt
 +\sum_{i,j}k^W_{i,t}Y_{i,t-}\sigma_{ij}\,dB_{j,t}-dD_t^W,
\]
where $D^W$ is increasing and accounts for both continuous trading losses and jumps. It follows that $ZW$ is a nonnegative local supermartingale. Localization, conditional Fatou and optional sampling give \eqref{eq:liquidation-budget}, including initial transfers by comparison with the state before the transfer. The left side is strictly positive almost surely.

For $m\ge1$ put
\[
 \tau_m=\inf\{u\in[0,T]: W_u<1/m\}\wedge T,\qquad
 \tau_*=\lim_{m\to\infty}\tau_m.
\]
These are stopping times, with $\tau_m\uparrow\tau_*$. On $\{\inf_{0\le u\le T}W_u=0\}$, right continuity gives $W_{\tau_m}\le 1/m$ for every $m$. If $\tau_m=\tau_*$ eventually then $W_{\tau_*}=0$. Otherwise $W_{\tau_*-}=0$, and the absence of positive jumps gives the same conclusion. This contradicts strict positivity at the stopping time $\tau_*$ and proves the pathwise bound.

For $p<0$, conditional H\"older with conjugate exponents $R$ and $R/(-p)$ gives
\[
\bigl(\E[(Z_T/Z_\tau)^{-p/R}\mid\mathcal F_\tau]\bigr)^R
\leq\E[W_T^p\mid\mathcal F_\tau]
       \bigl(\E[(Z_T/Z_\tau)W_T\mid\mathcal F_\tau]\bigr)^{-p}.
\]
The conditional exponential moment computed above and \eqref{eq:liquidation-budget} prove \eqref{eq:prefix-negative-moment}. Hence $W_\tau^p\leq C_T\E[W_T^p\mid\mathcal F_\tau]$. Conditional expectations of one integrable variable form a uniformly integrable family, proving uniform integrability and the required prefix moments. For $p>0$, the marked wealth budget and H\"older estimate in Proposition~\ref{prop:finite-bounds}, applied on each shorter horizon, give the required moment bound. Solvency and terminal strict positivity on every prefix have already been established.
\end{proof}

\subsection{Wealth bounds and the payoff class}\label{sec:existence}
The construction of a stationary solution uses the estimates of Section~\ref{sec:finite}. It requires neither confinement nor convergence of the normalized finite horizon values. A cash reserve gives continuity of the payoff operators and allows us to concatenate controls at deterministic times. An interpolation between liquidation and acquisition wealth yields a comparison at the solvency boundary.

Let $e_i$ be the $i$th coordinate vector of $\R^2$. The purchase and sale directions in $\R^3$ are
\[
d_i^+=(-h_i,e_i),\qquad d_i^-=(l_i,-e_i),
\qquad 1\leq i\leq 2.
\]
A function $F$ is nonincreasing under trades if $F(\zeta)\leq F(\xi)$ whenever an admissible instantaneous transfer takes $\xi\in\mathcal S$ to $\zeta\in\mathcal S$. Recall that $\mathscr C$ is the class of finite concave functions on $\mathcal S$ that are homogeneous of degree $p$, nonincreasing under trades and equal to $1/p$ at $e_0$.

\begin{lemma}\label{lem:payoff-class}
The set $\mathscr C$ is a nonempty compact convex subset of $C(\mathcal S)$ with the topology of locally uniform convergence. Every $F\in\mathscr C$ satisfies
\begin{equation}\label{eq:payoff-envelope}
\frac{\mathcal W(\xi)^p}{p}\leq F(\xi)
\leq\frac{\overline{\mathcal W}(\xi)^p}{p},\qquad pF(\xi)>0.
\end{equation}
\end{lemma}
\begin{proof}
The liquidation utility $F_0=\mathcal W^p/p$ belongs to $\mathscr C$. Liquidating $\xi$ and acquiring $\xi$ from $\overline{\mathcal W}(\xi)$ units of cash give the two inequalities in \eqref{eq:payoff-envelope}. They imply strict positivity of $pF$ and uniform bounds on every compact subset of $\mathcal S$, for both signs of $p$. Concavity on the open convex cone bounds all supporting slopes uniformly on each compact subset by comparison with values a fixed distance away in the coordinate directions. This gives local equicontinuity. The defining properties are closed under locally uniform limits and convex combinations. A diagonal Arzel\`a--Ascoli argument on a countable compact exhaustion proves compactness, since this exhaustion metrizes locally uniform convergence. The space $C(\mathcal S)$ with this topology is Hausdorff and locally convex.
\end{proof}

\begin{lemma}\label{lem:wealth-moments}
Fix $l_i<\nu_i<h_i$ and let $w_\nu=x+\nu\cdot y$. For any $q>0$ and $0<T_0<\infty$, the bounds
\begin{equation}\label{eq:wealth-moments}
\E\sup_{0\leq u\leq T}|\Xi_u|^q\leq C_{q,T_0}w_\nu(\xi)^q,
\qquad
\E\sum_i(L_{i,T}+M_{i,T})\leq C_{T_0}w_\nu(\xi)
\end{equation}
hold uniformly for $0<T\leq T_0$ and all admissible strategies on $[0,T]$, including initial transfers from $\Xi_{0-}=\xi$. Moreover,
\begin{equation}\label{eq:acquisition-budget}
\E[Z_u\overline{\mathcal W}(\Xi_u)]\leq\overline{\mathcal W}(\xi)\qquad(0\leq u\leq T),
\end{equation}
where $Z$ is the deflator in Proposition~\ref{prop:finite-bounds}.
\end{lemma}
\begin{proof}
On the closed solvency cone,
\[
w_\nu-\mathcal W
=\sum_i\bigl[(\nu_i-l_i)y_i^++(h_i-\nu_i)y_i^-\bigr].
\]
Thus $|\xi|\leq Cw_\nu(\xi)$ and $w_\nu\leq\overline{\mathcal W}\leq Cw_\nu$. Write $W_u^\nu=w_\nu(\Xi_u)$ and
\[
D_u=\sum_i\bigl[(h_i-\nu_i)L_{i,u}+(\nu_i-l_i)M_{i,u}\bigr].
\]
The equation for marked wealth has the form
\[
dW_u^\nu=W_{u-}^\nu\mu_u\,du
             +W_{u-}^\nu\theta_u\cdot dB_u-dD_u.
\]
The predictable coefficients $\mu,\theta$ are bounded because $|Y_{u-}|\leq C W_{u-}^\nu$. At zero marked wealth the state is zero, so both coefficients may be set to zero there. If $E$ solves $dE_u=E_u(\mu_u\,du+\theta_u\cdot dB_u)$ with $E_0=1$, variation of constants gives
\[
0\leq W_u^\nu
=E_u\left(w_\nu(\xi)-\int_{[0,u]}E_v^{-1}\,dD_v\right)
\leq w_\nu(\xi)E_u.
\]
The running maximum of $E$ has bounded moments of every positive order on $[0,T]$, uniformly for coefficients with these bounds. In fact, for $m>\max\{q,1\}$, $E^m$ is bounded by a deterministic constant times the stochastic exponential of $\int m\theta\cdot dB$, whose second moment is bounded uniformly on $[0,T]$. Doob's inequality proves the first bound in \eqref{eq:wealth-moments}. In particular, the martingale term of $W^\nu$ is square integrable. Taking expectations gives
$\E D_T\leq w_\nu(\xi)+C\int_0^T\E W_u^\nu\,du\leq C_{T_0}w_\nu(\xi)$.
Every transfer coefficient in $D$ is strictly positive, proving the second bound. These estimates use only solvency and the state dynamics, so they also apply before the terminal moment condition is checked.

For \eqref{eq:acquisition-budget}, let $a_i(y)=h_i y^+-l_i y^-$. As in Lemma~\ref{lem:liquidation-budget}, both one-sided local times of $Y_i$ at zero vanish because
\[
\frac1{\varepsilon}\int_0^u
\mathbf1_{\{|Y_{i,v-}|<\varepsilon\}}\,d[Y_i]^c_v
\leq\Sigma_{ii}\varepsilon u.
\]
In Tanaka's formula take the predictable slope $k_{i,u}^A=a_i'(Y_{i,u-})$ off zero and the left slope $l_i$ at zero. Continuous purchases and sales have nonpositive contributions. For jumps, subadditivity of $a_i$ and the inequality
\[
-h_i\Delta L_i+l_i\Delta M_i
+a_i(\Delta L_i-\Delta M_i)\leq0
\]
give the same conclusion, including simultaneous trades. Consequently, with $A_u=\overline{\mathcal W}(\Xi_u)$,
\[
dA_u=rA_{u-}\,du
 +\sum_i k_{i,u}^A Y_{i,u-}b_i\,du
 +\sum_{i,j}k_{i,u}^A Y_{i,u-}\sigma_{ij}\,dB_{j,u}-dD_u^A,
\]
where $D^A$ is increasing. Multiplication by $Z$ cancels the excess return drift. Since $A\geq0$, localization and Fatou's lemma give \eqref{eq:acquisition-budget}.
\end{proof}

For $F\in\mathscr C$ and $t>0$, every expectation in the definition of $\mathsf S_tF$ is finite. For $p<0$, \eqref{eq:payoff-envelope} bounds $|F|$ by $\mathcal W^p/|p|$. For $p>0$, Lemma~\ref{lem:wealth-moments} controls the growth of $F$.

\begin{proposition}\label{prop:payoff-operator}
For $F\in\mathscr C$ and $t>0$,
\begin{equation}\label{eq:general-payoff-bounds}
\frac{\mathcal W(\xi)^p}{p}e^{prt}
\leq\mathsf S_tF(\xi)
\leq\frac{\overline{\mathcal W}(\xi)^p}{p}e^{p\lambda_{\rm M}t}.
\end{equation}
The normalized operator
\begin{equation}\label{eq:normalized-operator}
\mathcal N_tF=\frac{\mathsf S_tF}{p\mathsf S_tF(e_0)}
\end{equation}
is well defined and maps $\mathscr C$ into itself.
\end{proposition}
\begin{proof}
The cash strategy gives the lower bound. For the upper bound use $F\leq\overline{\mathcal W}^p/p$ and apply the H\"older argument in Proposition~\ref{prop:finite-bounds} to \eqref{eq:acquisition-budget}, with $\overline{\mathcal W}(\Xi_t)$ in place of terminal liquidation wealth. For $p<0$, the resulting moment lower bound becomes a utility upper bound after division by $p$. Thus $p\mathsf S_tF(e_0)$ is positive and finite.

Scaling controls proves homogeneity of degree $p$ in the initial portfolio. Convex combinations of states and controls, followed by concavity of $F$, prove concavity of $\mathsf S_tF$. For $p<0$, the mixed terminal liquidation wealth dominates a positive multiple of either component wealth for a nontrivial mixture. For $p>0$, the moment estimate applies. We can conclude that the mixed control is admissible. An initial transfer followed by an admissible control proves the finite transfer inequalities. Division by the positive normalizing constant preserves these properties and gives value $1/p$ at $e_0$.
\end{proof}

\subsection{Continuity through a cash reserve}
\begin{proposition}\label{prop:cash-continuity}
For every fixed $t>0$, both $F\mapsto\mathsf S_tF$ and $\mathcal N_t$ are continuous on $\mathscr C$ for locally uniform convergence.
\end{proposition}
\begin{proof}
Fix $0<\varepsilon<1$. Split the initial portfolio into two parts. Run $(1-\varepsilon)$ times an arbitrary admissible strategy $\pi$ on the first part, and liquidate the remaining part into cash. The combined state is
\begin{equation}\label{eq:cash-buffer-state}
\Xi_s^{\pi,\varepsilon}
=(1-\varepsilon)\Xi_s^\pi
 +\varepsilon\mathcal W(\xi)e^{rs}e_0.
\end{equation}
Linearity of the state equations realizes this as an admissible control from $\xi$, including the initial liquidation. Concavity and homogeneity of $\mathcal W$ give
\[
\mathcal W(\Xi_s^{\pi,\varepsilon})
\geq(1-\varepsilon)\mathcal W(\Xi_s^\pi)
       +\varepsilon\mathcal W(\xi)e^{rs}
\geq\varepsilon\mathcal W(\xi)e^{rs}.
\]
In particular, all negative terminal moments of the buffered strategy are finite. Let $\mathsf S_t^\varepsilon F$ denote the supremum over these buffered strategies. Since $F$ is concave and $F(ae_0)=a^p/p$,
\begin{equation}\label{eq:buffer-loss}
(1-\varepsilon)\mathsf S_tF(\xi)
+\varepsilon\frac{\mathcal W(\xi)^p}{p}e^{prt}
\leq\mathsf S_t^\varepsilon F(\xi)
\leq\mathsf S_tF(\xi).
\end{equation}
By \eqref{eq:general-payoff-bounds}, the difference between the two operators is at most $C_{K,t}\varepsilon$ on any compact $K\Subset\mathcal S$, uniformly over $F\in\mathscr C$.

Suppose $F_m\to F$ locally uniformly. For fixed $\varepsilon$, the buffered terminal states from $K$ satisfy $\mathcal W\geq c_{K,t,\varepsilon}>0$. Their intersections with $\{w_\nu\leq M\}$ therefore lie in a compact subset of $\mathcal S$. On this set $F_m-F$ converges uniformly to zero. If $p>0$, the envelope gives $|F_m|+|F|\leq C(w_\nu)^p$, and for any $q>p$ Lemma~\ref{lem:wealth-moments} bounds the remaining expected tail by $CM^{p-q}$. If $p<0$, the lower bound on $\mathcal W$ makes $|F_m|+|F|$ uniformly bounded, and the tail is bounded by $CM^{-q}$ for any $q>0$. All constants are uniform over the buffered strategies and starting points in $K$. Hence
\[
\sup_{\xi\in K,\,\pi\in\mathcal A_t(\xi)}
\E_\xi\bigl|F_m(\Xi_t^{\pi,\varepsilon})
                   -F(\Xi_t^{\pi,\varepsilon})\bigr|\longrightarrow0.
\]
The buffered operators thus converge locally uniformly. First let $m\to\infty$ and then $\varepsilon\downarrow0$ in \eqref{eq:buffer-loss} to obtain the same conclusion for $\mathsf S_t$. The denominator in \eqref{eq:normalized-operator} converges to a positive number, proving continuity of $\mathcal N_t$.
\end{proof}

\begin{proposition}\label{prop:semigroup}
For $F\in\mathscr C$ and $s,t>0$, the payoff operators satisfy
\begin{equation}\label{eq:semigroup}
\mathsf S_s(\mathsf S_tF)=\mathsf S_{s+t}F.
\end{equation}
Here the operators extend to positive multiples of $\mathscr C$ by positive homogeneity. Moreover, $\mathsf S_hF\to F$ locally uniformly as $h\downarrow0$, uniformly for $F\in\mathscr C$.
\end{proposition}
\begin{proof}
Every supergradient $q$ of $F$ satisfies $q\cdot d_i^\pm\leq0$. Note that trade from $\xi-\varepsilon d_i^\pm$ to $\xi$ and use the supporting plane inequality at $\xi$. Homogeneity gives $q\cdot\xi=pF(\xi)>0$. The trading inequalities imply $q_x\geq0$, and equality would force all components of $q$ to vanish. We can deduce that $q_x>0$ and that $F$ is increasing in cash.

Take an admissible control on $[0,s+t]$. Its restriction to $[0,s]$, including the trades at $s$, is admissible by Lemma~\ref{lem:liquidation-budget}. Write $\bar B_u=B_{s+u}-B_s$ and $\bar L_u=L_{s+u}-L_s$, with analogous notation for $\bar M$. For the $i$th row $\sigma_i$ of $\sigma$, put
\[
G_i(u)=\exp\{(\alpha_i-\tfrac12\Sigma_{ii})u+\sigma_i\cdot\bar B_u\}.
\]
The restarted state is given pathwise by
\begin{align*}
Y_{i,s+u}&=G_i(u)\left(Y_{i,s}+
 \int_{(0,u]} G_i(v)^{-1}\,d(\bar L_i-\bar M_i)_v\right),\\
X_{s+u}&=e^{ru}\left(X_s+
 \sum_i\int_{(0,u]} e^{-rv}\,d(l_i\bar M_i-h_i\bar L_i)_v\right).
\end{align*}
These are Stieltjes integrals, by variation of constants. For a newly started rule with an initial trade, one includes the atom at zero and starts from the state before the transfer.

On the canonical Brownian space, choose versions of the control values at a countable dense set of times containing $s$ and $s+t$, each Borel measurable in the path stopped at that time. This is possible since the usual Brownian filtration at each deterministic time agrees with the natural filtration up to null sets. Disintegrate Wiener measure into the past and the independent increments $\bar B$. For almost every past the countable versions agree with the original ones for almost every increment path. Right limits recover the control at the remaining times and are adapted by right continuity of the augmented increment filtration. Monotonicity and finiteness of the terminal values hold outside a conditional null set, on which the rule can be redefined. The displayed pathwise formulas identify the state from the fixed portfolio $\Xi_s$. Solvency follows at the dense times and hence everywhere by right continuity, including the specified terminal time. Terminal strict positivity and integrability of the liquidation moment follow by conditioning. Thus almost every past gives an admissible continuation and
\[
\E[F(\Xi_{s+t})\mid\mathcal F_s]\leq\mathsf S_tF(\Xi_s).
\]
Optimizing gives $\mathsf S_{s+t}F\leq\mathsf S_s(\mathsf S_tF)$.

Conversely, fix an admissible prefix and $\delta>0$. Consider any state $\zeta\in\mathcal S$ at the start of a continuation. By \eqref{eq:buffer-loss}, there is a buffered rule from $\zeta$ with expected payoff $J>\mathsf S_tF(\zeta)-\delta/3$. Choose $0<a<1$ close enough to one that $a^pJ>\mathsf S_tF(\zeta)-2\delta/3$. From a nearby state $z=(x,y)$ adjust the risky holdings to $a\zeta_y$. The resulting portfolio is $a\zeta+c(z)e_0$, where
\[
c(z)=x-a\zeta_x-\sum_i
 \bigl[h_i(a\zeta_{y_i}-y_i)^+-l_i(a\zeta_{y_i}-y_i)^-\bigr].
\]
This function is continuous and $c(\zeta)=(1-a)\mathcal W(\zeta)>0$. On a sufficiently small neighborhood, $c(z)$ is bounded below by a positive constant. The transfer segment stays solvent by convexity of $\mathcal S$. Follow the chosen rule scaled by $a$, leaving $c(z)$ in cash. Homogeneity and cash monotonicity give expected payoff at least $a^pJ$. By continuity of $\mathsf S_tF$ the loss is below $\delta$ on a possibly smaller neighborhood.

On a compact set $K\Subset\mathcal S$, choose a finite cover $U_1,\ldots,U_m$ by these neighborhoods, with a fixed buffered rule and a fixed scale $a_j$ assigned to each $U_j$. The neighborhoods may be chosen so that their reserves have positive lower bounds. Set
\[
E_1=K\cap U_1,\qquad
E_j=(K\cap U_j)\setminus\bigcup_{k<j}U_k\quad(2\leq j\leq m).
\]
These sets form a Borel partition of $K$. On $\{\Xi_s\in E_j\}$, make the initial adjustment described above and run the scaled $j$th rule with the increments $B_{s+u}-B_s$, keeping the reserve in cash. The event is $\mathcal F_s$-measurable and the initial adjustment is a Borel function of $\Xi_s$, so the concatenated control is adapted. The adjustment, the initial transfers of the continuation and any terminal trades of the prefix are added at time $s$. The linear state equations give exactly the state after the successive transfers. The control remains increasing in each component and of finite variation. On $K$ the reserves bound negative moments uniformly and the state moment bounds control positive moments. Outside $K$ liquidate and hold cash. There the terminal liquidation moment is $e^{prt}W_s^p$, integrable by prefix admissibility, where $W_s=\mathcal W(\Xi_s)$. Hence the concatenation is admissible.

For this prefix the expected loss is bounded by
\[
\delta+\E\left[\mathbf1_{\{\Xi_s\notin K\}}
 \left(\mathsf S_tF(\Xi_s)-e^{prt}W_s^p/p\right)\right].
\]
The difference inside the expectation is nonnegative and integrable by \eqref{eq:general-payoff-bounds}, the prefix moment and Lemma~\ref{lem:wealth-moments}. Exhaust $\mathcal S$ by compact sets, let $\delta\downarrow0$ and optimize over prefixes. This proves the reverse inequality in \eqref{eq:semigroup}.

For the assertion at zero, supporting slopes at $\xi\in K$ are uniformly bounded. Applying a supporting plane to the state equation and using $q\cdot d_i^\pm\leq0$ and Lemma~\ref{lem:wealth-moments} gives $\mathsf S_hF(\xi)\leq F(\xi)+C_Kh$. For the lower bound take a bounded neighborhood of $K$ with closure in $\mathcal S$. Make no trades until exit and then liquidate and hold cash. The diffusion stopped at exit has expected squared maximal displacement at most $C_K h$ for $0<h\leq1$, by boundedness of the stopped coefficients and the martingale maximal inequality. The exit probability is $O_K(h)$ and the liquidation strategy on exit ends in a fixed compact cash interval inside $\mathcal S$. Uniform local bounds and the equi-Lipschitz estimate from Lemma~\ref{lem:payoff-class} now give $\mathsf S_hF(\xi)\geq F(\xi)-C_K\sqrt h$.
\end{proof}

\begin{proposition}\label{prop:terminal-barrier}
Let $d_i=h_i-l_i$ and, for $t>0$, define
\begin{equation}\label{eq:barrier-rate}
a_i(t)=\frac{d_i}{t l_i},\qquad
K_t=r+\frac1{2R}\max_{\epsilon\in\{-1,1\}^2}
(b+\epsilon\odot a(t))^T\Sigma^{-1}(b+\epsilon\odot a(t)),
\end{equation}
where $\odot$ denotes componentwise multiplication. For every $F\in\mathscr C$,
\begin{equation}\label{eq:terminal-barrier}
\mathsf S_tF(\xi)\leq e^{pK_t t}\frac{\mathcal W(\xi)^p}{p}.
\end{equation}
The constant is finite for each $t>0$ and satisfies $K_t\geq\lambda_{\rm M}$.
\end{proposition}
\begin{proof}
Fix the horizon $t$ and an arbitrary admissible strategy. For $0\leq u\leq t$, set
\[
D(\xi)=\overline{\mathcal W}(\xi)-\mathcal W(\xi)=\sum_i d_i|y_i|,
\qquad Q_u=\mathcal W(\Xi_u)+\frac ut D(\Xi_u).
\]
Write $W_u=\mathcal W(\Xi_u)$ and $A_u=\overline{\mathcal W}(\Xi_u)$. By Lemmas~\ref{lem:liquidation-budget} and~\ref{lem:wealth-moments},
$Q_u=(1-u/t)W_u+(u/t)A_u$ satisfies
\begin{align*}
dQ_u={}&\left(rQ_{u-}+\sum_i b_i k_{i,u}Y_{i,u-}+\frac1tD(\Xi_{u-})\right)du\\
 &+\sum_{i,j}k_{i,u}Y_{i,u-}\sigma_{ij}\,dB_{j,u}-dD_u^Q,
\end{align*}
where $k_{i,u}=(1-u/t)k^W_{i,u}+(u/t)k^A_{i,u}\in[l_i,h_i]$ and
$dD_u^Q=(1-u/t)dD_u^W+(u/t)dD_u^A\geq0$. This expression includes the singular continuous parts and all jumps of the transfers. Lemma~\ref{lem:liquidation-budget} gives $\inf_{0\leq u\leq t}Q_u\geq\inf_{0\leq u\leq t}W_u>0$ almost surely.

Let us denote $v_i=k_{i,u}Y_{i,u-}/Q_{u-}$. Since $k_{i,u}\geq l_i$,
\[
\frac{D(\Xi_{u-})}{tQ_{u-}}\leq\sum_i a_i(t)|v_i|,
\qquad
b\cdot v+\sum_i a_i(t)|v_i|-\frac R2v^T\Sigma v\leq K_t-r.
\]
For the second inequality, maximize the linear term over the $4$ sign vectors and then complete the square in $v$. Dropping the nonnegative absolute value term before maximizing in $v$ gives $K_t\geq\lambda_{\rm M}$.

Apply It\^o's formula to $H_u=e^{pK_t(t-u)}Q_u^p/p$. The drift apart from trading is
\[
e^{pK_t(t-u)}Q_{u-}^p
\left[r-K_t+b\cdot v+\frac{D(\Xi_{u-})}{tQ_{u-}}
                         -\frac R2v^T\Sigma v\right]\leq0.
\]
The continuous trading term and the total jump increments of $H$ are nonpositive since utility is increasing. The initial trade gives $H_0\leq H_{0-}$. Stop the Brownian integral when its quadratic variation first reaches $m$, or at $t$ if earlier. These stopping times equal $t$ eventually almost surely by pathwise boundedness of $\Xi$ and the positive lower bound on $Q$. At every such time $\tau_m$, the stopped integral has mean zero, giving $\E H_{\tau_m}\leq H_{0-}$. For $p>0$ use Fatou's lemma. For $p<0$ the bound $|H_\tau|\leq C_t W_\tau^p$ and Lemma~\ref{lem:liquidation-budget} give uniform integrability over all stopping times $\tau\leq t$. In either case $\E H_t\leq H_{0-}$. Since $Q_{0-}=\mathcal W(\xi)$ and $Q_t=\overline{\mathcal W}(\Xi_t)$, this is
\[
\E\frac{\overline{\mathcal W}(\Xi_t)^p}{p}
\leq e^{pK_t t}\frac{\mathcal W(\xi)^p}{p}.
\]
The payoff envelope and the supremum over admissible strategies prove \eqref{eq:terminal-barrier}.
\end{proof}

\begin{proposition}\label{prop:discrete-eigenpair}
For every $\delta>0$ there are $\Phi_\delta\in\mathscr C$ and $\eta_\delta\in\R$ such that
\begin{equation}\label{eq:discrete-eigenpair}
\mathsf S_\delta\Phi_\delta
=e^{\eta_\delta\delta}\Phi_\delta,
\qquad r\leq\eta_\delta/p\leq\lambda_{\rm M}.
\end{equation}
\end{proposition}
\begin{proof}
By Lemma~\ref{lem:payoff-class} and Propositions~\ref{prop:payoff-operator} and~\ref{prop:cash-continuity}, $\mathcal N_\delta$ is a continuous map of a nonempty compact convex set into itself in a Hausdorff locally convex space. The Schauder--Tychonoff fixed point theorem \cite[Corollary~17.56]{AB06} applies. Let $\Phi_\delta$ be a fixed point and put
\[
\eta_\delta=\delta^{-1}\log\bigl(p\mathsf S_\delta\Phi_\delta(e_0)\bigr).
\]
The fixed point equation gives the first assertion. At $e_0$, both acquisition and liquidation wealth equal one. Applying \eqref{eq:general-payoff-bounds} and accounting for the sign of $p$ proves the second assertion.
\end{proof}

\subsection{The stationary limit and the growth rate}\label{sec:eigen-limit}
\begin{theorem}\label{thm:interior-existence}
There exist $\eta\in\R$ and $\Phi\in\mathscr C$ such that $\Phi$ is a viscosity solution of \eqref{eq:stationary} on $\mathcal S$ and
\[
r\leq\eta/p\leq\lambda_{\rm M}.
\]
One can take $\Phi$ to be a locally uniform subsequential limit of the fixed points in \eqref{eq:discrete-eigenpair} along $\delta_m=1/m!$. This choice satisfies
\begin{equation}\label{eq:continuous-eigenpair}
\mathsf S_t\Phi=e^{\eta t}\Phi\qquad(t\geq0).
\end{equation}
\end{theorem}
\begin{proof}
For $\delta_m=1/m!$, choose a pair $(\eta_{\delta_m},\Phi_{\delta_m})$ from Proposition~\ref{prop:discrete-eigenpair}. Compactness and the eigenvalue bounds give a subsequence along which $\Phi_{\delta_m}\to\Phi\in\mathscr C$ locally uniformly and $\eta_{\delta_m}\to\eta$ with $r\leq\eta/p\leq\lambda_{\rm M}$. For every positive rational $q$, the ratio $q/\delta_m$ is an integer for all sufficiently large $m$. The semigroup property and positive homogeneity in the payoff give $\mathsf S_q\Phi_{\delta_m}=e^{\eta_{\delta_m}q}\Phi_{\delta_m}$. By Proposition~\ref{prop:cash-continuity} this identity passes to the limit. For any real $t>0$ take rationals $q\uparrow t$ with $q<t$. By Proposition~\ref{prop:semigroup},
\[
\mathsf S_t\Phi=\mathsf S_{t-q}(\mathsf S_q\Phi)
=e^{\eta q}\mathsf S_{t-q}\Phi\longrightarrow e^{\eta t}\Phi.
\]
This proves \eqref{eq:continuous-eigenpair}.

Let $\varphi$ be a $C^2$ lower test for $\Phi$ at $\xi\in\mathcal S$. Choose a closed ball centered at $\xi$ in the contact neighborhood on which $\varphi\leq\Phi$. Run the uncontrolled diffusion $\Xi^0$ until the earlier of time $h$ and the first exit $\tau$ from the open ball. Upon exit liquidate and hold cash. The rule is admissible, and for $0<h\leq1$ the terminal states lie in a fixed compact subset of $\mathcal S$. The stopped diffusion has bounded coefficients. Its expected fourth power of the maximal displacement up to time $h$ is $O(h^2)$, by the martingale maximal inequality, so $\mathbb P(\tau\leq h)=O(h^2)$. Using the lower test off the exit event, the bounded loss on that event, and It\^o's formula gives
\begin{align*}
e^{\eta h}\Phi(\xi)
&=\mathsf S_h\Phi(\xi)
\geq \E\varphi(\Xi^0_{h\wedge\tau})-O(h^2)\\
&=\Phi(\xi)+\E\int_0^{h\wedge\tau}\mathcal G\varphi(\Xi^0_u)\,du-O(h^2)
=\Phi(\xi)+h\mathcal G\varphi(\xi)+o(h).
\end{align*}
Thus $\eta\Phi(\xi)-\mathcal G\varphi(\xi)\geq0$. For each direction $d_i^\pm$ and small $a>0$,
$\varphi(\xi+ad_i^\pm)\leq\Phi(\xi+ad_i^\pm)\leq\Phi(\xi)$.
It follows that $D\varphi(\xi)\cdot d_i^\pm\leq0$, completing the supersolution proof.

Now let $\varphi$ be an upper test at $\xi$. The subsolution inequality is automatic if one of the $4$ trading residuals is nonpositive. Otherwise $D\varphi(\xi)\cdot d_i^\pm<0$ for every $i$ and both signs. Concavity makes
\[
\ell(\zeta)=\Phi(\xi)+D\varphi(\xi)\cdot(\zeta-\xi)
\]
a global supporting plane. In a ball $B_\rho(\xi)$ on which $\Phi\leq\varphi$, choose a smooth cutoff $0\leq\chi\leq1$ supported in the ball, equal to one on its concentric half ball, with $|D\chi|\leq C/\rho$. Define $\psi=\ell+\chi(\varphi-\ell)$, equal to $\ell$ outside the ball. Then $\psi\geq\Phi$ on $\mathcal S$ and $\psi=\varphi$ near $\xi$. Since $\varphi-\ell=O(\rho^2)$ and $D(\varphi-\ell)=O(\rho)$ on the ball, we can fix $\rho$ small enough that some $\kappa_0>0$ satisfies
\begin{equation}\label{eq:strict-trade-test}
D\psi(\zeta)\cdot d_i^\pm\leq-\kappa_0
\qquad(\zeta\in\R^3,\ 1\leq i\leq 2).
\end{equation}
The gradient of $\psi$ is bounded and its Hessian has compact support. Note that $|\mathcal G\psi(\zeta)|\leq C(1+|\zeta|)$.

Take an $h^2$-optimal admissible control for $\mathsf S_h\Phi(\xi)$ and put $J_u=\sum_i(L_{i,u}+M_{i,u})$, including initial transfers. It\^o's formula and \eqref{eq:strict-trade-test} imply
\begin{equation}\label{eq:small-time-control}
e^{\eta h}\Phi(\xi)-h^2
\leq\E\Phi(\Xi_h)
\leq\Phi(\xi)+\E\int_0^h\mathcal G\psi(\Xi_u)\,du-\kappa_0\E J_h.
\end{equation}
For jumps integrate \eqref{eq:strict-trade-test} along the straight transfer segment. This accounts for simultaneous trades as well. The stochastic integral has mean zero by Lemma~\ref{lem:wealth-moments}. That lemma and linear growth bound the expected integral in \eqref{eq:small-time-control} by $O(h)$ in absolute value. It follows that $\E J_h=O(h)$.

The state equations and the martingale maximal inequality now give
\[
\E\sup_{u\leq h}|\Xi_u-\xi|
\leq C\left(\E J_h+\int_0^h\E|\Xi_u|\,du+
              \left(\int_0^h\E|\Xi_u|^2\,du\right)^{1/2}\right)
=O(\sqrt h).
\]
The uniform second moment bound controls the tails of $\mathcal G\psi(\Xi_u)$. Continuity at $\xi$ and the preceding estimate therefore give
\[
\E\int_0^h\mathcal G\psi(\Xi_u)\,du
=h\mathcal G\varphi(\xi)+o(h).
\]
Discard the nonpositive trading term in \eqref{eq:small-time-control}, subtract $\Phi(\xi)$, divide by $h$ and let $h\downarrow0$. This gives $\eta\Phi(\xi)-\mathcal G\varphi(\xi)\leq0$ and proves the subsolution inequality. Thus \eqref{eq:stationary} holds throughout $\mathcal S$.
\end{proof}

\begin{corollary}\label{cor:stationary-boundary}
For the solution in Theorem~\ref{thm:interior-existence}, let $C=\exp\{p(K_1-\eta/p)\}>0$. Then
\begin{equation}\label{eq:stationary-boundary}
\frac{\mathcal W^p}{p}\leq\Phi\leq C\frac{\mathcal W^p}{p}.
\end{equation}
In particular, $p\Phi$ and $\mathcal W^p$ are globally comparable. As $\mathcal W\downarrow0$, $\Phi\to0$ if $p>0$, and $\Phi\to-\infty$ if $p<0$.
\end{corollary}
\begin{proof}
The lower bound is the payoff envelope. Apply Proposition~\ref{prop:terminal-barrier} at $t=1$ and use \eqref{eq:continuous-eigenpair} for the upper bound. We have $C\geq1$ when $p>0$ and $C\leq1$ when $p<0$. Multiplication by $p$ with its appropriate sign gives the two sided positive moment comparison and the asserted limits.
\end{proof}

\begin{corollary}\label{cor:value-growth}
For the stationary solution above, $\eta/p$ is the optimal value growth rate and satisfies
\[
\lim_{T\to\infty}\frac1{pT}\log\bigl(pV_T(\xi)\bigr)=\eta/p
\qquad(\xi\in\mathcal S).
\]
\end{corollary}
\begin{proof}
Choose $m,M>0$ with $m\mathcal W^p\leq p\Phi\leq M\mathcal W^p$. For $p>0$ optimize by taking suprema of these positive payoffs. For $p<0$ take infima, since multiplication of the utility supremum by $p$ reverses the order. In both cases the semigroup eigenrelation gives
\[
m\,pV_T(\xi)\leq e^{\eta T}p\Phi(\xi)\leq M\,pV_T(\xi).
\]
Taking logarithms and dividing by $pT$ gives the limit for either sign of $p$.
\end{proof}

\begin{proof}[Proof of Theorem~\ref{thm:main-growth}]
Theorem~\ref{thm:interior-existence} gives the pair $(\eta,\Phi)$, the viscosity property and the eigenrelation. Corollary~\ref{cor:stationary-boundary} gives \eqref{eq:main-boundary-comparison}, and Corollary~\ref{cor:value-growth} gives the growth limit together with its bounds.
\end{proof}

\subsection{Market conditions for confinement}\label{sec:market-confinement}
We give sufficient conditions for \eqref{eq:confinement}, which can be checked before differentiability of the stationary solution is known. Throughout this subsection we assume that
\begin{equation}\label{eq:positive-merton}
 \pi^{\rm M}_i>0\qquad(0\le i\le 2).
\end{equation}
For $v\in\R^2$ let $v_0=1-\mathbf1^Tv$ and define
\[
 g(v)=r+b\cdot v-\frac R2v^T\Sigma v
     =\lambda_{\rm M}-\frac R2(v-\pi^{\rm M})^T\Sigma(v-\pi^{\rm M}).
\]
The constant $\Delta>0$ in \eqref{eq:Delta-main} is the loss in maximal growth on the union of the three planes of zero holdings. To see this, note that for any $a\ne0$ the minimum of $(v-\pi^{\rm M})^T\Sigma(v-\pi^{\rm M})$ on $a^Tv=d$ equals
$(a^T\pi^{\rm M}-d)^2/(a^T\Sigma^{-1}a)$. This follows by Cauchy--Schwarz, with equality when $v-\pi^{\rm M}$ is a multiple of $\Sigma^{-1}a$. Taking $(a,d)=(\mathbf1,1)$ and $(e_i,0)$ gives
\[
 \max_{\{v:\,\prod_{i=0}^2 v_i=0\}}g(v)=\lambda_{\rm M}-\Delta.
\]

\begin{proposition}\label{prop:growth-gap-confinement}
Let $\Phi$ be a finite concave viscosity subsolution of \eqref{eq:stationary} on $\mathcal S$ that is homogeneous of degree $p$, with $p\Phi>0$. Under \eqref{eq:positive-merton}, the condition
\begin{equation}\label{eq:growth-gap-confinement}
 \lambda_{\rm M}-\frac{\eta}{p}<\Delta
\end{equation}
implies \eqref{eq:confinement}.
\end{proposition}
\begin{proof}
Let us define $H=(p\Phi)^{1/p}>0$. This function is homogeneous of degree one and has convex upper level sets, since $\Phi=U(H)$ is concave and $U$ is increasing. To see that $H$ is concave, let $a=H(\xi)$, $d=H(\zeta)$ and $0<\theta<1$. The convex combination of $\xi/a$ and $\zeta/d$ with weights proportional to $\theta a$ and $(1-\theta)d$ lies in $\{H\geq1\}$. Homogeneity gives the claim.

Fix $\xi\in\mathcal N^+$ and a supporting gradient $q^\Phi\in\partial^+\Phi(\xi)$ satisfying all four trading inequalities strictly. The directional chain rule gives $H'(\xi,v)\leq H(\xi)^{1-p}q^\Phi\cdot v$ in every direction $v$. By concavity and homogeneity,
\[
 q=H(\xi)^{1-p}q^\Phi\in\partial^+H(\xi),\qquad
 q\cdot\xi=H(\xi).
\]
The strict trading inequalities imply $q_x>0$ and $l_i<q_{y_i}/q_x<h_i$. Thus $q\cdot\zeta\geq q_x\mathcal W(\zeta)>0$ on $\mathcal S$. The smooth upper test $U(q\cdot\zeta)$ for $\Phi$ at $\xi$ has gradient $q^\Phi$ there. The viscosity subsolution inequality gives
\begin{equation}\label{eq:support-growth-bound}
 0\geq
 \frac{\eta\Phi(\xi)-\mathcal G[U(q\cdot\,)](\xi)}{H(\xi)^p}
 =\frac{\eta}{p}-g(v),
 \qquad
 v_i=\frac{y_iq_{y_i}}{H(\xi)}\quad(1\le i\le 2).
\end{equation}
Here $v_0=xq_x/H(\xi)$.

If $\eta/p>\lambda_{\rm M}$, \eqref{eq:support-growth-bound} implies $\mathcal N^+=\varnothing$. Otherwise the compact ellipsoid
\[
 E=\{v:g(v)\geq\eta/p\}
\]
is contained in the open simplex $\{v:v_i>0,\ 0\le i\le 2\}$. To see this, note that its center lies in the simplex by \eqref{eq:positive-merton}, and \eqref{eq:growth-gap-confinement} places its squared radius in the $\Sigma$ metric strictly below the squared distance to every boundary hyperplane.

Let us denote $\rho_i=q_{y_i}/q_x$. For any fixed $\nu_i\in(l_i,h_i)$,
\[
 \frac{\xi}{w_\nu(\xi)}
 =\frac{\bigl(v_0,(v_i/\rho_i)_{i=1}^2\bigr)}
        {v_0+\sum_{i=1}^2\nu_i v_i/\rho_i}.
\]
The right side is a continuous function of $(v,\rho)$ on the compact set $E\times\prod_{i=1}^2[l_i,h_i]$ and has strictly positive coordinates there. Its image contains every normalized point of $\mathcal N^+$, proving confinement.
\end{proof}

\begin{proposition}\label{prop:small-cost-confinement}
Fix $r,\alpha,\Sigma,R$ satisfying \eqref{eq:positive-merton}. Suppose
$0<l_i(\varepsilon)\leq1\leq h_i(\varepsilon)$, $l_i(\varepsilon)<h_i(\varepsilon)$ and
$l_i(\varepsilon),h_i(\varepsilon)\to1$ as $\varepsilon\downarrow0$ for every $i$. Let $(\eta_\varepsilon,\Phi_\varepsilon)$ be a stationary pair furnished by Theorem~\ref{thm:interior-existence}. Then
\[
 \frac{\eta_\varepsilon}{p}\longrightarrow\lambda_{\rm M}.
\]
For all sufficiently small $\varepsilon$ this solution satisfies \eqref{eq:confinement}.
\end{proposition}
\begin{proof}
By Corollary~\ref{cor:value-growth}, $\lambda_\varepsilon:=\eta_\varepsilon/p$ is the optimal long run value growth rate. Proposition~\ref{prop:finite-bounds} gives $\lambda_\varepsilon\leq\lambda_{\rm M}$.

For a lower bound, fix a block length $\tau>0$ and put $\pi_i=\pi_i^{\rm M}$ for $0\le i\le 2$. Start a block with mid price wealth one and holdings $(\pi_0,\pi_1,\pi_2)$. Hold these positions without trading until the end of the block. Immediately before rebalancing, the holdings and their sum are
\[
 G_0=\pi_0e^{r\tau},\qquad
 G_i=\pi_i\exp\{(\alpha_i-\tfrac12\Sigma_{ii})\tau+\sigma_i\cdot B_\tau\}
 \quad(1\le i\le 2),\qquad J_0=\sum_{i=0}^2 G_i,
\]
where $\sigma_i$ is the $i$th row of $\sigma$. Rebalance to the same fractions of the remaining mid price wealth $J_\varepsilon$. The self-financing condition requires
\begin{equation}\label{eq:block-rebalance}
 J_\varepsilon+\sum_{i=1}^2\left[
 (h_i-1)(\pi_iJ_\varepsilon-G_i)^+
 +(1-l_i)(G_i-\pi_iJ_\varepsilon)^+
 \right]=J_0.
\end{equation}
Here $l_i,h_i$ correspond to $\varepsilon$. Let $\kappa_\varepsilon=\max_{1\le i\le 2}\{h_i-1,1-l_i\}$ and take $\varepsilon$ small enough that $\kappa_\varepsilon<1/2$. The left side is continuous and piecewise linear in $J_\varepsilon$, with each slope at least $1-\kappa_\varepsilon\sum_{i=1}^2\pi_i\geq1-\kappa_\varepsilon$. Its value at zero is smaller than $J_0$, and its value at $J_0$ is at least $J_0$. The unique positive solution is a measurable function of the holdings and satisfies
\begin{equation}\label{eq:block-cost-bound}
 (1-2\kappa_\varepsilon)J_0\leq J_\varepsilon\leq J_0.
\end{equation}
Note that the total cost is at most
$\kappa_\varepsilon\sum_{i=1}^2(\pi_iJ_\varepsilon+G_i)\leq2\kappa_\varepsilon J_0$.

All holdings remain positive during each block and on the straight transfer segment at its end. By homogeneity of \eqref{eq:block-rebalance} in the holdings and independence of Brownian increments, successive blocks give independent, identically distributed wealth multipliers $J_{\varepsilon,k}$. Initial acquisition from one unit of cash and terminal liquidation contribute only the fixed factors
\[
 a_\varepsilon=\left(\pi_0+\sum_{i=1}^2 h_i\pi_i\right)^{-1},
 \qquad c_\varepsilon=\pi_0+\sum_{i=1}^2 l_i\pi_i.
\]
Thus liquidated wealth at time $m\tau$, including the last rebalance, is
$a_\varepsilon c_\varepsilon\prod_{k=1}^m J_{\varepsilon,k}$.
The controls have finite variation on each finite horizon. All positive moments are finite, and \eqref{eq:block-cost-bound} together with $J_0\geq\pi_0e^{r\tau}>0$ bounds negative moments. The strategy is admissible. Comparing its utility with the optimal value and passing to the limit $m\to\infty$ gives
\begin{equation}\label{eq:block-growth}
 \frac1{p\tau}\log\E[J_\varepsilon^p]\leq\lambda_\varepsilon.
\end{equation}
For $p<0$, multiplication of the utility comparison by $p$ and division of its logarithm by $p$ both reverse the order, giving the same inequality.

For fixed $\tau$, \eqref{eq:block-cost-bound} gives $J_\varepsilon\to J_0$ and convergence of the $p$th moments. For $p>0$ use the lognormal moments, and for $p<0$ use $J_\varepsilon\geq\pi_0e^{r\tau}/2$ for sufficiently small $\varepsilon$. For the buy and hold wealth $J_0(t)$, It\^o's formula gives
\[
 \E[J_0(\tau)^p]=1+p\,g(\pi)\tau+o(\tau)
               =1+p\lambda_{\rm M}\tau+o(\tau)
 \qquad(\tau\downarrow0).
\]
Note that the risky fractions lie in the simplex and converge to $\pi$ as time tends to zero. The strictly positive cash holding and lognormal moments justify taking expectations and passing to the limit in the drift for either sign of $p$. First let $\varepsilon\downarrow0$ in \eqref{eq:block-growth} with $\tau$ fixed, and then let $\tau\downarrow0$. This gives
$\liminf_{\varepsilon\downarrow0}\lambda_\varepsilon\geq\lambda_{\rm M}$.
The upper bound proves convergence. Since $\Delta>0$ is fixed, \eqref{eq:growth-gap-confinement} holds for all sufficiently small $\varepsilon$, and Proposition~\ref{prop:growth-gap-confinement} completes the proof.
\end{proof}

\section{Trading boundaries and long horizon limits}\label{sec:proofs2}
In this section, we prove Theorems~\ref{thm:geometry}, \ref{thm:policy} and \ref{thm:turnpike}. Sections~\ref{sec:chart}--\ref{sec:extend} establish the regularity of the stationary payoff and of the trading boundaries. Sections~\ref{sec:verify}--\ref{sec:turnpike} treat the reflected policy and the convergence results.

\subsection{Adapted coordinates and ellipticity}\label{sec:chart}

Fix $s_i\in\{l_i,h_i\}$ and work in a chart where
\[
w=w_s=x+s\cdot y>0,\qquad z=y/w,\qquad \Phi(x,y)=w^p f(z).
\]
This transformation is used in \cite{CD13}. Since
$f(z)=\Phi(1-s\cdot z,z)$, concavity of $\Phi$ implies concavity of $f$ on each convex subdomain of the chart. Write
\[
Q_f=pf-z\cdot Df.
\]
By direct differentiation, we can easily check that
\begin{equation}\label{eq:directions}
\Phi_x=w^{p-1}Q_f,\qquad
\Phi_{y_i}=w^{p-1}(f_i+s_iQ_f),\qquad
(\partial_{y_i}-s_i\partial_x)\Phi=w^{p-1}f_i.
\end{equation}
It follows that the lower and upper trading constraints become, respectively,
\[
f_i+(s_i-l_i)Q_f\geq0,\qquad (h_i-s_i)Q_f-f_i\geq0.
\]
For a selected sell constraint, $s_i=l_i$ and the constraint is $f_i\geq0$. For a selected buy constraint, $s_i=h_i$ and it is $-f_i\geq0$.

For the transformed generator, set
\begin{align*}
q&=\diag(z)s,& K&=q^T\Sigma q,& m&=r+\sum_i(\alpha_i-r)q_i,\\
B_s&=(I-zs^T)\diag(z),& a_s&=B_s\Sigma B_s^T.
\end{align*}
With $A:B=\sum_{i,j}A_{ij}B_{ij}$, we obtain
\begin{equation}\label{eq:generator}
w^{-p}(\mathcal G\Phi-\eta\Phi)
=\frac12 a_s:D^2f+\beta_s\cdot Df+c_s f,
\end{equation}
where
\begin{align}
(\beta_s)_i&=z_i\left[\alpha_i-m+(p-1)\bigl((\Sigma q)_i-K\bigr)\right],\label{eq:beta}\\
c_s&=pm+\frac12p(p-1)K-\eta.\label{eq:c}
\end{align}
For example,
\[
(a_s)_{ij}=z_i z_j\bigl[\Sigma_{ij}-(\Sigma q)_i-(\Sigma q)_j+K\bigr].
\]
The matrix determinant lemma gives
\[
\det B_s=(1-s\cdot z)\prod_i z_i.
\]
We therefore restrict the local elliptic argument to compact sets avoiding $z_i=0$ and $1-s\cdot z=0$. The latter is the zero cash section. We make no regularity assertion at the solvency boundary.

To orient any combination of selected buy and sell constraints, let $\epsilon_i=1$ for a sell constraint and $\epsilon_i=-1$ for a buy constraint, and write $z=\mathsf E u$, where $\mathsf E=\diag(\epsilon_1,\epsilon_2)$. The reflected section $\widetilde f(u)=f(\mathsf E u)$ has selected constraints $\widetilde f_i\geq0$. Its coefficients are
\[
\widetilde a(u)=\mathsf E a_s(\mathsf E u)\mathsf E,
\qquad \widetilde\beta(u)=\mathsf E\beta_s(\mathsf E u),
\qquad \widetilde c(u)=c_s(\mathsf E u).
\]
Reflection preserves concavity and uniform ellipticity. We suppress the tildes when working in an oriented chart.

\begin{remark}
On the cash normalized section the trading constraints depend on the gradient of the unknown, in contrast to the fixed gradient box studied in \cite{CQ26}. The adapted section makes the selected constraints coordinate bounds, at the cost of coefficients that vary along the trading direction. For example, $\partial_{z_1z_1}(a_s)_{22}=2\Sigma_{11}s_1^2z_2^2>0$ for $z_2>0$. For this reason Proposition~\ref{prop:onejump} derives the equation for a trading incentive directly in distributions, for general smooth coefficients.
\end{remark}

\subsection{The unit level of the certainty equivalent}\label{sec:cash-geometry}
For the geometric analysis we suppose that $\Phi$ is a finite concave viscosity solution of \eqref{eq:stationary} that is homogeneous of degree $p$, nonincreasing under admissible instantaneous trades, and satisfies \eqref{eq:main-boundary-comparison} and \eqref{eq:confinement}. Recall that $H=(p\Phi)^{1/p}$ and $K=\prod_{i=1}^2[-h_i,-l_i]$, and let $\sigma_K(y)=\max_{q\in K}q\cdot y$. Thus $\mathcal W(x,y)=x-\sigma_K(y)$. We use $\partial u$ for the subdifferential of a convex function and $\partial^+H$ for the superdifferential of a concave function.

\begin{proposition}\label{prop:cash-coordinate}
For each $y\in\R^2$ there is a unique $u(y)$ such that $H(u(y),y)=1$. The function $u$ is convex, and there are constants $0<c_*\le C_*<\infty$ such that
\begin{equation}\label{eq:cash-growth}
 c_*\le u(y)-\sigma_K(y)\le C_*,
 \qquad \partial u(y)\subset K.
\end{equation}
At $X=(u(y),y)$ the supporting gradients are given by
\begin{equation}\label{eq:cash-support}
 \partial^+\Phi(X)=\partial^+H(X)
 =\left\{\frac{(1,-q)}{u(y)-y\cdot q}:q\in\partial u(y)\right\}.
\end{equation}
In particular, if
\[
 N_u=\{y:\partial u(y)\cap\operatorname{int}K\ne\varnothing\},
\]
then $\{(u(y),y):y\in\overline{N_u}\}$ is a compact subset of the strictly positive orthant.
\end{proposition}
\begin{proof}
The function $H$ is positive and homogeneous of degree one. Its upper level sets are convex since $\Phi=U(H)$ and $U$ is increasing. For $a=H(X)$ and $d=H(Y)$, the convex combination of $X/a$ and $Y/d$ with weights proportional to $\theta a$ and $(1-\theta)d$ lies in $\{H\ge1\}$. Homogeneity gives concavity of $H$. For $w\in\partial^+H(X)$, Euler's identity gives $w\cdot X=H(X)>0$. Trading from $X-\varepsilon D$ to $X$ in any purchase or sale direction $D$ gives $w\cdot D\le0$ by the supporting inequality. Consequently $l_iw_x\le w_{y_i}\le h_iw_x$ and $w_x>0$, since $w_x=0$ would imply $w=0$. Applying the supporting inequality at the larger cash balance proves strict increase in cash.

By \eqref{eq:main-boundary-comparison}, $H$ is bounded above and below by positive multiples of $\mathcal W$ for either sign of $p$. Existence, uniqueness and the two bounds on $u-\sigma_K$ follow. The epigraph of $u$ is $\{H\ge1\}$, so $u$ is convex. Applying the subgradient inequality along rays and using \eqref{eq:cash-growth} gives $q\cdot d\le\sigma_K(d)$ for every $d$ and $q\in\partial u(y)$. This proves $q\in K$. In particular,
\begin{equation}\label{eq:cash-margins}
 c_*\le m:=u(y)-q\cdot y\le u(0)\le C_* .
\end{equation}

For $q\in\partial u(y)$ and $(x',y')\in\mathcal S$, let $s=H(x',y')$. Then $x'/s=u(y'/s)\ge m+q\cdot y'/s$, so $(1,-q)/m$ supports $H$ at $X$. Conversely, restriction of a supporting plane of $H$ to its unit level gives $q=-w_y/w_x\in\partial u(y)$ and $w_x=1/m$. Finally, at this level $U'(1)=1$, so the directional derivatives of $H$ and $\Phi$ agree and their superdifferentials coincide. The unit level representative of a position $\xi$ on the normalization plane in \eqref{eq:confinement} is $\xi/H(\xi)$. This is a continuous map on the compact closure in that condition. Formula \eqref{eq:cash-support} and homogeneity therefore give the last assertion.
\end{proof}

\begin{lemma}\label{lem:cash-interior}
The set $N_u$ is open, $u$ is smooth there, and
\[
 0\le D^2u\le L_0 I\quad\text{in }N_u
\]
for a finite constant $L_0>0$.
\end{lemma}
\begin{proof}
At $X=(u(y),y)$ with $y\in N_u$ there is a strict supporting gradient of $\Phi$. If the superdifferential were not a singleton, take distinct elements $w,w'$ whose midpoint satisfies every trading constraint strictly, by mixing with a strict element. Let $d=w-w'$. Since $d\cdot X=0$ and $u(y)>0$, the risky components $d_y$ cannot all vanish. The function
\[
 \Phi(X)+\tfrac12(w+w')\cdot(Z-X)-\frac{(d\cdot(Z-X))^2}{4\varepsilon}
\]
touches $\Phi$ from above at $X$, as is seen by comparison with the smaller of the two supporting planes in $|d\cdot(Z-X)|<\varepsilon$. The second order contribution to the residual in \eqref{eq:stationary} equals
$ d_y^T\diag(y)\Sigma\diag(y)d_y/(4\varepsilon)>0$
and tends to infinity. This contradicts the subsolution inequality. Formula \eqref{eq:cash-support} gives differentiability of $u$ at $y$. Local boundedness and the closed graph of the subdifferential now show that all supporting slopes nearby belong to $\operatorname{int}K$. We can conclude that $N_u$ is open.

The homogeneous section of $\Phi$ in \eqref{eq:directions} satisfies a linear elliptic equation near such a point. In fact, a sectional test lifts to a test by multiplication by the positive factor $w^p$, and the strict constraints leave only the linear branch. Its principal matrix is positive definite since
$\det[(I-zs^T)\diag(z)]=(1-s\cdot z)\prod_i z_i\ne0$
in the positive chart. Interior elliptic regularity gives smoothness of $\Phi$ there. Its cash derivative is positive, so the implicit function theorem yields smoothness of $u$ on $N_u$.

For later use we derive the equation on this unit level. Write
\[
 q=Du(y),\quad m=u-y\cdot q,\quad L=D^2u(y),\quad
 C=(I+yq^T/m)\diag(y)\sigma,\quad b=\alpha-r\mathbf1.
\]
Here $\odot$ denotes componentwise multiplication. At $X=(u(y),y)$ one has
$DH=(1,-q)/m$ and $D^2H\,X=0$. On tangent vectors $T(d)=(q\cdot d,d)$, differentiation of $H(u(y),y)=1$ twice gives
$D^2H[T(d),T(d)]=-d^TLd/m$.
For any risky displacement $a$,
\[
 (0,a)=T\big((I+yq^T/m)a\big)-(q\cdot a)X/m .
\]
Since $D^2\Phi=D^2H-R\,DH\otimes DH$ at $H=1$, substitution into \eqref{eq:stationary} gives
\begin{equation}\label{eq:cash-residual}
 \frac{\tr(C^TLC)}{2m}+\frac{\eta}{p}-r
 +\frac{b\cdot(y\odot q)}{m}
 +\frac{R}{2m^2}\left|\sigma^T(y\odot q)\right|^2=0
 \qquad(y\in N_u).
\end{equation}
The matrix $CC^T$ is uniformly positive definite there. Note that $q\in K$, \eqref{eq:cash-margins} holds,
$\det(I+yq^T/m)=u(y)/m$, and Proposition~\ref{prop:cash-coordinate} bounds $u$ and every $y_i$ above and away from zero on $\overline{N_u}$. All lower order terms are uniformly bounded. The claimed estimate follows from $L\ge0$ and \eqref{eq:cash-residual}.
\end{proof}

\begin{theorem}\label{thm:cash-c11}
The convex conjugate
\[
 v(q)=\sup_{y\in\R^2}\{q\cdot y-u(y)\}
\]
has effective domain $K$, and $v(q)-|q|^2/(2L_0)$ is convex on $K$. Note that $Du$ exists everywhere and is globally Lipschitz with constant $L_0$. Moreover, $H,\Phi\in C^{1,1}_{\rm loc}(\mathcal S)$.
\end{theorem}
\begin{proof}
By \eqref{eq:cash-growth}, $v$ is finite on $K$ and infinite outside it. For $q\in\operatorname{int}K$, the objective tends to $-\infty$ as $|y|\to\infty$. Every maximizer $y$ satisfies $q\in\partial u(y)$, so belongs to $N_u$. In particular $N_u$ is nonempty. For $q'$ sufficiently close to $q$, the segment from $y$ to $y+(q'-q)/L_0$ lies in $N_u$. Evaluating the supremum at this new point and using Lemma~\ref{lem:cash-interior} gives
\[
 v(q')\ge v(q)+y\cdot(q'-q)+\frac{|q'-q|^2}{2L_0}.
\]
Thus $v-|\cdot|^2/(2L_0)$ has a local affine lower support at every interior point. This implies convexity on the interior. To see this, note that on any closed segment in the interior subtract the chord. If a positive maximum occurred, every maximizer would be interior, and its local lower support along the segment would have zero slope. The maximum set would be both relatively open and closed in the segment, contradicting the endpoint values. Along a segment from an interior point to any point of $K$, convexity and lower semicontinuity of $v$ give convergence to its endpoint value. Approximating both endpoints from the interior proves the assertion on $K$.

If $q\in\partial u(y)$, the definition of the conjugate gives $y\in\partial v(q)$. Applying the strong convexity inequality along the segment from $q$ to $q'$ and taking the one-sided derivative at $q$ gives
\[
 v(q')\ge v(q)+y\cdot(q'-q)+\frac{|q'-q|^2}{2L_0},\qquad q'\in K.
\]
For $q'\in\partial u(y')$, adding the reverse inequality yields
\begin{equation}\label{eq:cash-monotonicity}
 (q'-q)\cdot(y'-y)\ge |q'-q|^2/L_0.
\end{equation}
Taking $y'=y$ gives a singleton subdifferential, and Cauchy--Schwarz gives the Lipschitz estimate.

Finally, $s=H(x,y)$ solves $x=s u(y/s)$. The derivative of the right side with respect to $s$ is $u(y/s)-(y/s)\cdot Du(y/s)\ge c_*$. The implicit function theorem gives a $C^1$ solution. Its first derivatives are locally Lipschitz by this positive lower bound and the Lipschitz estimate for $Du$. Composition with $U$ gives the assertion for $\Phi$.
\end{proof}

\begin{proposition}\label{prop:cash-strict}
At each $y\in N_u$ the matrix $D^2u(y)$ is positive definite.
\end{proposition}
\begin{proof}
Use the notation of \eqref{eq:cash-residual}. Suppose $Le=0$ at $y$ for a nonzero vector $e$, and let subscripts on $L,q,m,C$ denote directional derivatives. Since $u_{ee}\ge0$ vanishes at this point, $Du_{ee}=0$. Hence
\[
 q_e=q_{ee}=0,\qquad m_e=m_{ee}=0,\qquad
 C_{ee}=2e(q\odot e)^T\sigma/m,\qquad LC_{ee}=0 .
\]
For arbitrary vectors $a,h\in\R^2$ the nonnegative function
\[
 t\longmapsto(e+th)^T L(y+ta)(e+th)
\]
vanishes at zero. Its second derivative there is nonnegative. Symmetry of the third and fourth derivatives of $u$ therefore gives
\[
 a^T L_{ee}a+4h^T L_e a+2h^TLh\ge0.
\]
Apply this inequality to the corresponding columns of $C$ and $C_e$ and sum. Since $LC_{ee}=0$, the result is
$\partial_{ee}\tr(C^TLC)\ge0$.
Taking two derivatives of \eqref{eq:cash-residual} in direction $e$ now yields
\[
 0=\frac{\partial_{ee}\tr(C^TLC)}{2m}
      +\frac{R}{m^2}|\sigma^T(e\odot q)|^2>0 .
\]
The strict inequality follows from $q_i\le-l_i<0$, $e\ne0$ and positive definiteness of $\Sigma$. This contradiction proves the claim.
\end{proof}

\begin{corollary}\label{cor:cash-dual}
The map $Du:N_u\to\operatorname{int}K$ is a smooth diffeomorphism, with inverse $Dv$. In particular, $N_u$ is connected.
\end{corollary}
\begin{proof}
Surjectivity follows from attainment in the definition of $v$ for interior slopes. Two distinct points with the same interior gradient would make $u$ affine on their joining segment. Every point of this segment would have that same gradient, contradicting Proposition~\ref{prop:cash-strict}. The inverse function theorem supplies a smooth inverse. Substitution of the unique maximizer into $v$ and differentiation identify this inverse with $Dv$.
\end{proof}

For $q\in K$ let $I=\{i:q_i\in\{-h_i,-l_i\}\}$, $J=\{1,2\}\setminus I$, and define
\[
 X(q)=\{y:Du(y)=q\},\qquad
 N_K(q)=\{d:d\cdot(q'-q)\le0\ \text{for all }q'\in K\}.
\]
The notation $N_K(q)$ denotes the outward normal cone of the box.
The set $X(q)$ is closed and convex, being the set of maximizers defining $v(q)$. It is nonempty even for boundary slopes, as follows by taking limits of interior slopes, using compactness of $\overline{N_u}$ and continuity of $Du$.

\begin{proposition}\label{prop:cash-fibres}
For $y\in X(q)$ the set
\[
 E(q,y_J)=\{z\in\overline{N_u}:Du(z)=q,\ z_J=y_J\}
\]
is nonempty and compact. Moreover,
\begin{equation}\label{eq:cash-fibres}
 \{z\in X(q):z_J=y_J\}
   =\operatorname{conv}E(q,y_J)+N_K(q).
\end{equation}
Note that for a single active coordinate the first point of the contact ray belongs to $\overline{N_u}$.
\end{proposition}
\begin{proof}
For $I=\varnothing$ this is Corollary~\ref{cor:cash-dual}. Otherwise take a vector $d$ supported on $I$ with $d_i>0$ when $q_i=-h_i$ and $d_i<0$ when $q_i=-l_i$. For small $t>0$, minimize
\[
 u(z)-(q+td)\cdot z \qquad\text{subject to }z_J=y_J.
\]
A minimizer $z_t$ exists by \eqref{eq:cash-growth}, since all perturbed active slopes are interior. The competitor $y$ and the support $q$ at $y$ give
\begin{equation}\label{eq:cash-tilt}
 0\le u(z_t)-u(y)-q\cdot(z_t-y)\le t d\cdot(z_t-y).
\end{equation}
The minimizers stay bounded as $t\downarrow0$. In fact, $\sigma_K(z_t)-(q+td)\cdot z_t$ is uniformly bounded above by minimality and \eqref{eq:cash-growth}. Each coordinate contributes a nonnegative term. For $i\in I$ with $d_i z_{t,i}>0$ this contribution is at least $(h_i-l_i)|z_{t,i}|/2$ for small $t$. Thus the positive parts of $d_i z_{t,i}$ are bounded. Their negative parts are bounded as well, since \eqref{eq:cash-tilt} gives $d\cdot z_t\ge d\cdot y$.

Any limit $z_*$ belongs to $X(q)$ by \eqref{eq:cash-tilt}. Continuity of $Du$ gives $D_Ju(z_t)\to q_J$, while $D_Iu(z_t)=q_I+td_I$. Thus $z_t\in N_u$ for sufficiently small $t$, and $z_*\in E(q,y_J)$. This proves nonemptiness, and compactness is immediate. In particular
\[
 d\cdot y\le\max_{z\in E(q,y_J)}d\cdot z .
\]
This inequality holds for every strictly inward $d_I$, and by continuity also for weakly inward $d_I$. Since free coordinates are fixed on both sides, the components $d_J$ may be arbitrary. These are precisely the directions in which the support function of $N_K(q)$ is finite, with value zero. Separation from the closed convex set on the right of \eqref{eq:cash-fibres} gives the required inclusion for $y$, and the same argument applies to every point on the left. The reverse inclusion follows from convexity of $X(q)$ and $X(q)+N_K(q)\subset X(q)$, the latter by the subgradient inequality for $v$ on $K$. When $I$ is a singleton, minimizing the outward coordinate over the compact set $E(q,y_J)$ gives the endpoint.
\end{proof}

\subsection{Contact fibres on faces of the gradient box}\label{sec:cash-projection}
We compare several portfolios after scaling all cash and stock coordinates separately. This comparison will identify the endpoint of every set with common marginal prices.

For $q\in K$ use $X(q)$ and $N_K(q)$ from Proposition~\ref{prop:cash-fibres}.

\begin{theorem}\label{thm:cash-orthants}
For every $q\in K$ there is a unique point $P(q)\in\overline{N_u}$ such that
\begin{equation}\label{eq:cash-orthants}
 X(q)=P(q)+N_K(q).
\end{equation}
In particular, all points of $X(q)$ have the same coordinates in the free directions. If $q$ is interior, $P(q)=Dv(q)$.
\end{theorem}
\begin{proof}
Only the case $q\in\partial K$ remains after Corollary~\ref{cor:cash-dual}. Let $m=-v(q)>0$ and $w=(1,-q)/m$. By \eqref{eq:cash-support}, $w\cdot X\ge H(X)$, and
\[
 H(X)=w\cdot X=1
 \quad\Longleftrightarrow\quad
 X=(u(y),y)\ \text{with }y\in X(q).
\]
Here and below $X=(x,y)$ denotes a portfolio. Let $\mathcal D(q)$ be the set of $d\in\R^2$ for which $q+\delta d\in\operatorname{int}K$ for sufficiently small $\delta>0$. These directions are strictly inward on active coordinates and arbitrary on free coordinates.

By \eqref{eq:cash-fibres}, $X(q)$ is the sum of $N_K(q)$ and the convex hull of the compact set $X(q)\cap\overline{N_u}$. Note that the inclusion from left to right follows by applying that formula on each slice, and the reverse inclusion follows from convexity and invariance under addition of $N_K(q)$. For each $d\in\mathcal D(q)$, maximizers of $d\cdot y$ over $X(q)$ therefore exist and belong to this compact convex hull. Their portfolios lie in a fixed compact subset of the positive orthant, since $u(y)=m+q\cdot y$ on $X(q)$.

Choose finitely many directions $d_1,\ldots,d_k\in\mathcal D(q)$. We prove that they have a common maximizer. Let us denote by $\langle\cdot\rangle$ the arithmetic mean over the $k$ indices and let $X_j=(x_j,y_j)$ and $\bar X=\langle X_j\rangle$. Take a compact convex subset $D$ of the positive orthant containing the portfolios of all the above maximizers in its interior. For $\varepsilon>0$ small, set $c=\sqrt{\varepsilon}$ and minimize on $D^k$
\begin{equation}\label{eq:cash-jensen}
 H(\bar X)-\langle H(X_j)\rangle+
 \left\langle c\big(w\cdot X_j-H(X_j)+(w\cdot X_j-1)^2\big)
              -\varepsilon d_j\cdot y_j\right\rangle .
\end{equation}
The Jensen difference and each of the terms multiplied by $c$ are nonnegative. At a tuple of individual maximizers of $d_j\cdot y$, represented on $H=1$, all of these terms vanish, since the supporting plane also touches at their mean. Comparison with this tuple gives
\[
 \langle d_j\cdot y_j\rangle\ge
 \left\langle\max_{y\in X(q)}d_j\cdot y\right\rangle
\]
at any minimum. As $\varepsilon\downarrow0$ the terms multiplied by $c$ in parentheses tend to zero by compactness and $\varepsilon/c\to0$. Thus every limiting tuple has $H(X_j)=w\cdot X_j=1$, and the last inequality implies individual maximality at the limit. All minimizers are interior to $D^k$ for small $\varepsilon$.

The first order conditions at a minimizer read
\begin{equation}\label{eq:cash-jensen-gradient}
 (1+c)DH(X_j)=DH(\bar X)+c(2w\cdot X_j-1)w-\varepsilon(0,d_j).
\end{equation}
At any active index of $q$ the corresponding trading inequality annihilates $w$, is nonnegative on $DH(\bar X)$, and is strictly positive on $-(0,d_j)$ by the inward sign. All other inequalities are strict by continuity, since the limiting portfolios have gradient $w$. It follows that every $X_j$ lies in the strict continuation region for small $\varepsilon$, and $H$ is smooth near $X_j$.

The equation for $H$ in this region, with the supersolution inequality at every point of $\mathcal S$, is
\begin{equation}\label{eq:cash-H-branch}
 \frac{\eta}{p}H-\mathcal GH+\frac{R}{2H}
     \left|\sigma^T(y\odot D_yH)\right|^2=0 .
\end{equation}
This follows by testing \eqref{eq:stationary} with $U$ of a positive test for $H$ and dividing by $H^{p-1}$.

To test at $\bar X$, let $T_j$ be the diagonal matrix with entries $(X_j)_i/\bar X_i$ for $0\le i\le 2$. Then $\langle T_j\rangle=I_{3}$. In \eqref{eq:cash-jensen} replace $X_j$ by $T_j Z$ for $Z$ near $\bar X$. Minimality gives a smooth lower test for $H$ at $\bar X$, equal up to an additive constant to
\[
 \left\langle (1+c)H(T_j Z)
 -c\big(w\cdot T_j Z+(w\cdot T_j Z-1)^2\big)
 +\varepsilon(0,d_j)\cdot T_j Z\right\rangle.
\]
The generator commutes with diagonal changes of scale. The contributions of the explicit penalty terms are $O(c+\varepsilon)$ uniformly on the chosen compact set. The generator of the test at $\bar X$ is therefore
$(1+c)\langle \mathcal GH(X_j)\rangle+O(c+\varepsilon)$.
Apply the supersolution inequality in \eqref{eq:cash-H-branch} at $\bar X$ and substitute the equations at $X_j$. Pass to a convergent subsequence and use the same symbols for the limits. At all the limiting points, including their mean, $H=1$ and $DH=w$. The result is
\[
 \left|\sigma^T(\bar y\odot w_y)\right|^2
 \ge \left\langle\left|\sigma^T(y_j\odot w_y)\right|^2\right\rangle .
\]
Since $\Sigma$ is positive definite and $w_{y_i}>0$ for every $i$, equality in the reverse Jensen inequality forces all $y_j$ to coincide. This proves the common maximizer assertion.

The maximizing sets are closed subsets of a common compact set and have the finite intersection property. Select a common maximizer $P$ for all $d\in\mathcal D(q)$. Approximating each inward coordinate direction, and both signs of every free direction, gives $X(q)\subset P+N_K(q)$. Invariance under the normal cone gives equality. The cone is pointed, so $P$ is unique. Any strictly inward functional now has $P$ as its unique maximizer, and it also attains its maximum on $X(q)\cap\overline{N_u}$. Thus we can conclude that $P\in\overline{N_u}$.
\end{proof}

\subsection{The equation for a single trading incentive}\label{sec:onejump}
Write $z=(t,y)$ with $y\in\R$, and orient the selected
constraint as $f_t\geq0$. In the CRRA chart put $a=a_s/2$, $b=\beta_s$
and $c=c_s$, with the corresponding reflections understood. Write
\[
   Lf=a:D^2 f+b\cdot Df+cf,\qquad R=-Lf,\qquad g=f_t .
\]
Here $R$ denotes the residual until the end of the present proposition. The argument below
allows any smooth coefficients with $a$ symmetric and uniformly positive
definite. In particular, the tangential block $a_{yy}$ can vary with $t$.
A subscript $yy$ on a matrix denotes its tangential block, whereas
$\partial_t a$ denotes differentiation of the matrix.

\begin{proposition}\label{prop:onejump}
Let $D=(t_-,t_+)\times Y$ be a bounded open rectangle compactly contained
in the chart. Suppose $f$ is concave and $C^{1,1}$ near $\overline D$ and
solves
\[
               \min\{-Lf,f_t\}=0\qquad\text{in }D.
\]
Set $N=\{g>0\}\cap D$, $T=D\setminus N$, and
\[
   F=-(\partial_t a):D^2f-(\partial_t b)\cdot Df-(\partial_t c)f .
\]
Then
\begin{equation}\label{eq:onejump-main}
       Lg=\mathbf 1_N F\quad\text{in distributions}.
\end{equation}
Moreover, $g$ belongs to $W^{2,q}_{\rm loc}(D)$ for every
$1<q<\infty$, and $Dg=0$ on $T$. At every $P\in D\cap\partial N$,
\begin{equation}\label{eq:onejump-trace}
  \lim_{N\ni z\to P}a_{yy}(P):D^2_{yy}f(z)
      =-b(P)\cdot Df(P)-c(P)f(P).
\end{equation}
With $k(y)=f(t_+,y)$ and
$\ell(y)=\sup\big(\{t\in(t_-,t_+):g(t,y)>0\}\cup\{t_-\}\big)$,
one also has, for almost every $y$ with $t_-<\ell(y)<t_+$,
\begin{equation}\label{eq:onejump-k}
  a_{yy}(\ell(y),y):D^2k(y)+b_y(\ell(y),y)\cdot Dk(y)
     +c(\ell(y),y)k(y)=0,
\end{equation}
where $b_y$ is the vector of tangential components of $b$.
\end{proposition}

\begin{proof}
Since $f$ is $C^{1,1}$, its viscosity inequalities hold almost everywhere
by second order Taylor expansion and quadratic upper and lower tests.
Note that $R\geq0$ almost everywhere and $g\geq0$ everywhere.
On $N$ the equation is linear and uniformly elliptic, so $f$ is smooth
and $R=0$. Differentiating in distributions on all of $D$ gives
\begin{equation}\label{eq:onejump-distributions}
                      Lg=F-\partial_t R.
\end{equation}
The relevant information about $\partial_t R$ comes from the two sides
of the contact set.

Concavity makes $g$ nonincreasing in $t$, and $N$ has sections
$t<\ell(y)$ in $D$. The endpoint function is measurable since $N$ is open.
On $T$ one has $f(t,y)=k(y)$. The Sobolev level set property applied to
$f-k$ and then to its first derivatives gives $Df=(0,Dk)$ and
$D^2f=\operatorname{diag}(0,D^2k)$ almost everywhere there. Consequently,
for almost every fixed $y$, the residual is zero to the left of $\ell(y)$
and agrees almost everywhere to its right with the smooth function of $t$
\[
   R_*(t,y)=-a_{yy}(t,y):D^2k(y)-b_y(t,y)\cdot Dk(y)-c(t,y)k(y).
\]
If $\ell(y)<t_+$, its right trace at $\ell(y)$ is nonnegative, and
$\partial_t R_*=F$ almost everywhere in the contact interval. Integrating
against a compactly supported test function line by line gives
\[
   \partial_tR=\mathbf 1_T F+\mu,\qquad
   \langle\mu,\varphi\rangle
       =\int_{\{t_-<\ell<t_+\}}
          R_*(\ell(y),y)\varphi(\ell(y),y)\,dy .
\]
This is a nonnegative measure. No surface measure or derivative of $\ell$
enters the formula. It follows that $Lg\leq\mathbf 1_N F$ in distributions.

For the reverse inequality choose a smooth convex function
$\psi_\varepsilon$ vanishing on $(-\infty,\varepsilon]$, with
$0\leq\psi_\varepsilon'\leq1$ and $\psi_\varepsilon'=1$ on
$[2\varepsilon,\infty)$. Then $\psi_\varepsilon(g)$ is smooth on $D$,
as it is identically zero near every point of $T$. In $N$ one has
\[
 L\psi_\varepsilon(g)
  =\psi_\varepsilon'(g)F
    +\psi_\varepsilon''(g)(Dg)^TaDg
    +c\big(\psi_\varepsilon(g)-g\psi_\varepsilon'(g)\big).
\]
The last term is bounded in absolute value by $4\|c\|_\infty\varepsilon$,
and the middle term is nonnegative. The resulting lower bound is valid
on all of $D$. Passing to the limit in distributions, using the uniform
convergence $\psi_\varepsilon(g)\to g$ and dominated convergence on
the right, proves $Lg\geq\mathbf 1_NF$. Thus $\mu=0$, which gives
\eqref{eq:onejump-k} and the distributional equation in
\eqref{eq:onejump-main}.

Since the right-hand side is bounded, interior elliptic regularity gives
$g\in W^{2,q}_{\rm loc}(D)$ for every finite $q>1$. Here one can first
rewrite the equation in divergence form with a bounded right-hand side,
using $g\in W^{1,\infty}$, and then apply the interior $W^{2,q}$ estimates
for smooth coefficients. In particular $g\in C^{1,\alpha}_{\rm loc}(D)$
for every $0<\alpha<1$. Nonnegativity implies $Dg=0$ on $T$. In $N$ the
first row and column of $D^2f$ therefore tend to zero at $P$. The equation
$Lf=0$, continuity of $f,Df$ and the boundedness of $D^2f$ imply
\eqref{eq:onejump-trace}. Since the transverse variable is scalar and $a_{yy}(P)>0$, this identity also determines the transverse second derivative in the limit.
\end{proof}

\subsection{Curvature comparison and the trading rule}\label{sec:ratio}
We now use that there are just two stocks. On $N_u$ put
\[
 W=C/\sqrt m,\qquad A_0=WW^T/2,\qquad
 F(y,q,m)=\lambda-r+\frac{b\cdot(y\odot q)}m+
             \frac{R|\sigma^T(y\odot q)|^2}{2m^2},
\]
where $q=Du$, $m=u-y\cdot q$, $L=D^2u$ and $C=(I+yq^T/m)\diag(y)\sigma$ as in \eqref{eq:cash-residual}. Use the same formulas for $W,A_0,F$ on the plane. Define
\[
 \mathcal F(y,q,m,L)=A_0:L+F,\qquad
 \mathcal L=A_0:D^2+(\mathcal F_q-y\mathcal F_m)\cdot D
\]
with independent arguments in partial derivatives. We will use two inputs to the minimum principle. The mixed curvature tends to zero on approach to any point of $\partial N_u$. Where a diagonal curvature is small, a regularized minimum of directional curvatures has strictly negative image under $\mathcal L$. The use of concavity to control third derivatives is in the spirit of \cite{CQ26}. Here derivatives of the full matrix $W(y,q,m)$ enter the comparison.

\begin{lemma}\label{lem:trace}
If $y^k\in N_u$ tends to $y^0\in\partial N_u$ and $u_i(y^0)$ is an endpoint of its price interval, then $L(y^k)e_i\to0$. In particular $L_{12}(y^k)\to0$. If both prices are endpoints, $F(y^0,Du(y^0),m(y^0))=0$.
\end{lemma}
\begin{proof}
At a vertex $q$ of $K$, Theorem~\ref{thm:cash-orthants} gives a quadrant on which $u=m+q\cdot y$ with $m=-v(q)$. In the interior of that quadrant $H$ is locally linear by homogeneity, so the supersolution inequality gives $F(y,q,m)\ge0$ there and by continuity on its closure. At a limit of strict points the nonnegative trace in \eqref{eq:cash-residual} gives $F\le0$. We can deduce that $F=0$ there. Uniform ellipticity on strict points and $L\ge0$ now imply $L(y^k)\to0$.

If only $i$ is active, let $s_i=-u_i(y^0)$ and use the oriented chart in Section~\ref{sec:chart} at $(u(y^0),y^0)$. In a small rectangle all other constraints are strict by continuity. Proposition~\ref{prop:onejump} applies by Theorem~\ref{thm:cash-c11} and \eqref{eq:generator}. For $w=u(y)+s\cdot y$ and $z=\mathsf E y/w$, we have
\[
 u_i(y)+s_i=-\frac{\Phi_{y_i}-s_i\Phi_x}{\Phi_x}(u(y),y)
       =-\frac{\epsilon_i w^{p-1}}{\Phi_x(u(y),y)}g(z).
\]
The prefactor is locally Lipschitz because $\Phi_x>0$ by \eqref{eq:cash-support}. Both $g$ and $Dg$ tend to zero at the contact. Differentiating through strict points proves the claim.
\end{proof}

The coefficients of $\mathcal L$ are bounded by compactness of $\overline{N_u}$ and the second derivative bound. For a fixed $i\in\{1,2\}$ put
\[
 U_i=\min_{v\in\mathbb R^2}\{v^\top Lv+\varepsilon|v-e_i|^2\},
 \qquad d=\varepsilon(L+\varepsilon I_2)^{-1}e_i ,
\]
where $d$ is the minimizer. By diagonalization,
$\varepsilon L_{ii}/(L_0+\varepsilon)\le U_i\le L_{ii}$.

\begin{lemma}\label{lem:cash-energy}
There are fixed $\varepsilon,c,C,\delta_0>0$ such that wherever
$L_{ii}\le\delta_0$ in $N_u$,
\[
 \mathcal L U_i\le-c(1+|(D_d L)W|^2),\qquad
 |\mathcal L L_{12}|\le C(1+|(D_d L)W|).
\]
The derivative $D_d$ freezes the direction at the point of evaluation.
\end{lemma}
\begin{proof}
The first derivative of $(y,q,m)$ along that frozen direction is
$(d,Ld,-y\cdot Ld)$. The second derivative is
$(0,DL_{dd},-L_{dd}-y\cdot DL_{dd})$, with $L_{dd}=d^\top Ld$.
Use primes for these derivatives, and a hat on the second derivative
to omit the terms involving $DL_{dd}$. Twice differentiating the
equation and differentiating the minimum gives, with $B=(D_dL)W$,
\[
\begin{split}
 \mathcal L U_i
 &=-\operatorname{tr}((\widehat W'')^\top LW)
       -\widehat F''+\varepsilon|W'|^2\\
 &\quad-\left|(L+\varepsilon I_2)^{-1/2}
                 \{ B+(L+\varepsilon I_2)W'\}\right|^2.
\end{split}
\]
Matrix norms here are Frobenius norms. In fact differentiation of
$(L+\varepsilon I_2)d=\varepsilon e_i$ gives the correction
$-\operatorname{tr}(B^\top(L+\varepsilon I_2)^{-1}B)$ to
$\mathcal L L_{dd}$ by symmetry of third derivatives. The other
terms completing the square are $-2\operatorname{tr}((W')^\top B)$
and $-\operatorname{tr}((W')^\top LW')$.

On the compact closure of the jets $(y,q,m,L)$, if $L_{ii}=0$,
then $Le_i=0$, $d=e_i$,
$\widehat W''=2 e_i(q_i e_i)^\top\sigma/m^{3/2}$ and
$\widehat F''=R\Sigma_{ii}q_i^2/m^2$ is uniformly positive.
Choose $\varepsilon$ small and then $\delta_0$ small by compactness.
The first line of the formula for $\mathcal L U_i$ is uniformly strictly negative. Note that the trace vanishes on the limiting set $L_{ii}=0$, $W^\prime$ is bounded there independently of $\varepsilon$, and once $\varepsilon$ is fixed the minimum direction is continuous in $L$. For large $|B|$ the
negative square controls $-c|B|^2$, and bounded $|B|$ is covered
by reducing $c$. This proves the first estimate.

Reduce $\delta_0$ so that $|d|\ge1/2$ throughout this region. The matrices $W$ have uniformly bounded inverses by confinement and \eqref{eq:cash-margins}. In an orthonormal basis with $a=d/|d|$ and $b_*\perp a$, every component of $D^3u$ involving $a$ is bounded by $C|B|$ by symmetry and the formula for $B$. Differentiating the equation in direction $b_*$ gives $|A_0:D_{b_*} L|\le C$ because the first derivatives of $(y,q,m)$ are bounded. The only remaining component $D^3u[b_*,b_*,b_*]$ has coefficient $b_*^T A_0 b_*$ bounded below by a positive constant. Thus we can deduce that $|DL|\le C(1+|B|)$.
In the mixed second derivative of the equation, the terms
containing $DL_{12}$ and $D^2 L_{12}$ are included in
$\mathcal L L_{12}$. The remaining third derivatives enter only
through $\operatorname{tr}(W_1^\top(D_2L)W)$ and
$\operatorname{tr}(W_2^\top(D_1L)W)$, with $W_k$ the total first
derivatives. The other terms are bounded. This proves the claim.
\end{proof}

\begin{theorem}\label{thm:ratio}
There is a finite $M$ such that
\[
 |u_{12}|\le M\min\{u_{11},u_{22}\}
\]
everywhere in $N_u$ and almost everywhere in the plane. Both thresholds in \eqref{eq:thresholds} exist, are Lipschitz with constant $M$ and satisfy
\[
 \Pi(y)=P(Du(y)),\qquad \Pi(\R^2)=\overline{N_u}.
\]
\end{theorem}
\begin{proof}
Fix $i$ and the constants of Lemma~\ref{lem:cash-energy}. Take $M$ large enough that $M U_i\pm L_{12}$ are nonnegative for $L_{ii}\ge\delta_0$, using $L\le L_0 I$ and the lower bound on $U_i$. Increase $M$ so both functions have strictly negative image under $\mathcal L$ wherever $L_{ii}<\delta_0$, using $1+t\le 2(1+t^2)$ for $t\ge0$. Their lower limits at the boundary are nonnegative by Lemma~\ref{lem:trace}. Since $N_u$ is bounded, any negative infimum would be attained at an interior minimum in the second region, which is impossible. Now use $U_i\le L_{ii}$. Outside $N_u$ at least one component of $Du$ is an endpoint. The weak gradient of a Lipschitz function is zero almost everywhere on each fixed level set, so at least one row of $D^2u$ vanishes almost everywhere there.

On any line parallel to $e_i$, the function $u_i$ is continuous and nondecreasing. For $q=Du(y)$, $y_i=P_i(q)$ when $q_i$ is interior, $y_i\le P_i(q)$ at $-h_i$ and $y_i\ge P_i(q)$ at $-l_i$, by \eqref{eq:cash-orthants}. All $P_i$ lie in a fixed bounded interval. Thus each endpoint is attained on a nonempty closed ray with finite endpoint, defining \eqref{eq:thresholds}. The two endpoints are strictly separated by continuity. Mollifying $u_i$ and then passing to the limit shows it is nondecreasing along $M e_i+e_j$ and $M e_i-e_j$, by the curvature inequality. Starting on an upper ray and moving in these directions preserves membership. Starting on a lower ray and moving in the opposite directions does the same. Interchanging the two transverse coordinates of comparison gives the two Lipschitz bounds.

For a contact at $y$, replace $y_i$ by $P_i(q)$, leaving $y_j$ fixed. The new point still belongs to $X(q)$ by \eqref{eq:cash-orthants}. It is the endpoint of that contact ray. Otherwise a further inward step would keep $u_i$ constant along the segment. The supporting plane of slope $q$ would then still touch at its other end, contrary to \eqref{eq:cash-orthants}. This proves the clipping formula even if both constraints bind. The continuous map $\Pi$ fixes $N_u$ and hence its closure. Its image lies in that closure. It follows that every $q\in K$ has just one preimage in $\overline{N_u}$. The resulting continuous bijection on compact sets has continuous inverse.
\end{proof}

\subsection{An elliptic equation across the trading regions}\label{sec:extend}
In this section $A(y)=A_0(y,Du(y),m(y))$ and $F(y)=F(y,Du(y),m(y))$. The matrix $A$ may degenerate outside the positive orthant. Projection before evaluating $A$ avoids this degeneracy.

\begin{theorem}\label{thm:extension}
On $\R^2$ the unit cash function satisfies
\begin{equation}\label{eq:frozen}
 (A\circ\Pi):D^2u+F\circ\Pi=0.
\end{equation}
It has bounded, globally Lipschitz second derivatives. The original residual satisfies
\begin{equation}\label{eq:strict-res}
 A(y):D^2u(y)+F(y)=0\quad(y\in\overline{N_u}),\qquad
 A(y):D^2u(y)+F(y)>0\quad(y\notin\overline{N_u}).
\end{equation}
\end{theorem}
\begin{proof}
We first prove \eqref{eq:frozen} almost everywhere. In $N_u$ this is \eqref{eq:cash-residual}. On a quadrant with both prices fixed it follows from affinity and Lemma~\ref{lem:trace}. The four Lipschitz threshold graphs have planar measure zero. It remains to treat a single contact ray. Order coordinates as $(w,t)=(y_i,y_j)$, let $u_i=q_i^*$ on that ray, let $\beta(t)$ be its threshold and write $\epsilon=1$ on a sell ray and $-1$ on a buy ray. The endpoint has its other price interior. This persists for nearby $t$ by continuity. Locally on the contact side
\[
 u(w,t)=q_i^* w+k(t)
\]
with $k\in C^{1,1}$, obtained by evaluating at a fixed $w$ strictly beyond all nearby thresholds. The price $u_j$ along each such ray is constant by the supporting plane argument. Thus $u_j(\beta(t),t)=k'(t)$. At every nearby endpoint Lemma~\ref{lem:trace} and \eqref{eq:cash-residual} give the limits from $N_u$
\[
 L_{ij},L_{ii}\to0,\qquad L_{jj}\to -F(\beta(t),t)/A_{jj}(\beta(t),t).
\]
For a sufficiently short compact interval of $t$, the curves $(\beta(t)-\epsilon s,t)$ lie in $N_u$ for all small $s>0$. In fact, the other constraints are strict and the opposite threshold is separated. Integrate the derivative $L_{ji}\beta'+L_{jj}$ of $u_j$ along these curves between any two transverse points. Bounded convergence as $s\downarrow0$ identifies $k''$ with the displayed continuous quotient. Since $\Pi(w,t)=(\beta(t),t)$, this proves the equation on the ray. These neighborhoods cover the open single contact regions.

The projected coefficients are bounded and globally Lipschitz by Theorem~\ref{thm:ratio}, compactness and \eqref{eq:cash-margins}. The projected matrix is uniformly positive definite by Lemma~\ref{lem:cash-interior}. First difference quotients of $u$ solve a linear equation with this principal matrix and a bounded right side, by the coefficient bounds and $u\in C^{1,1}$. Interior $W^{2,s}$ estimates \cite[Chapter~9]{GT01} on translated unit balls therefore yield locally uniform $W^{3,s}$ bounds for $u$ after subtracting a constant, for each $1<s<\infty$. Sobolev embedding gives a uniform $C^{0,\alpha}$ bound on $D^2u$ for each $\alpha<1$. This proves \eqref{eq:frozen} everywhere.

To obtain the endpoint exponent, differentiate \eqref{eq:frozen} weakly. Each $u_i$ solves a uniformly elliptic nondivergence equation with bounded right side. At $y\in N_u$ let $d=\operatorname{dist}(y,\partial N_u)$ and select any active index $i$ at a nearest boundary point $y^*$. The function $g=\pm(u_i-u_i(y^*))$, with the nonnegative sign choice for its values, is globally nonnegative and vanishes at $y^*$. The inhomogeneous Harnack inequality for strong solutions \cite[Chapter~9]{GT01} on $B_{4d}(y^*)$ gives $\sup_{B_{d/2}(y)}g\le C d^2$ for $d\le1$. In this latter ball $\Pi$ is the identity. In
\[
 A:D^2g=\mp\{(\partial_i A):D^2u+\partial_i F\}
\]
the right side has bounded H\"older norm, uniformly in $y$, by the preceding estimate on $D^2u$ and smooth dependence on the lower derivatives. Applying the interior Schauder estimate after dividing $g(y+d\,\cdot)$ by $d^2$ gives $|D^2u_i(y)|\le C$. In dimension two the only third derivative left is $u_{jjj}$ for $j\ne i$. The equation differentiated in $j$ bounds it since $A_{jj}$ is bounded below. Points with $d>1$ are handled on balls of fixed size.

On each active level of $u_i$, $Du_i=0$ by the extremum property, and $D^2u_i=0$ almost everywhere there by the Sobolev level set property applied to $Du_i$. The differentiated projected equation again controls $u_{jjj}$ almost everywhere. Since the weak third derivatives already belong to $L^s_{\rm loc}$, these bounds give a globally Lipschitz Hessian with no singular interface term. The implicit relation $x=H u(y/H)$ has derivative $m>0$ on the right with respect to $H$. It transfers the local $C^{2,1}$ regularity to $H$ and $\Phi$. The viscosity inequalities are now classical.

Finally $D^2u$ is constant on each $X(q)$ by the ray formula and continuity, and is zero on each vertex quadrant. On any such set $q,m,L$ are fixed. In the expansion
\[
 C=\diag(y)\sigma+y(q\odot y)^T\sigma/m,
\]
all rows corresponding to active indices are annihilated on the left by $L^{1/2}$, and the other rows are affine in the moving coordinates. Thus $\|L^{1/2}C\|^2/(2m)$ is convex along the set. The term $F$ is strictly convex there by positive definiteness and $q_i\ne0$. The sum is nonnegative by the classical supersolution inequality, and zero at $P(q)$ by continuity from $N_u$. Strict convexity excludes a second zero. This proves \eqref{eq:strict-res}.
\end{proof}

\begin{proof}[Proof of Theorem~\ref{thm:geometry}]
Proposition~\ref{prop:cash-coordinate}, Corollary~\ref{cor:cash-dual}, Theorem~\ref{thm:ratio} and Theorem~\ref{thm:extension} give the convexity of $u$, the Lipschitz Hessian, the regularity of $H$ and $\Phi$, the pointwise validity of \eqref{eq:stationary}, the properties of $N_u$ and of the map $Du$, and the thresholds. The homeomorphism of Theorem~\ref{thm:ratio} identifies the simultaneous contacts in $\overline{N_u}$ with the four distinct vertices of $K$.
\end{proof}

\subsection{Attainment, verification and reflection}\label{sec:verify}
The proofs here use the semigroup eigenfunction, the elementary budget estimates and the geometry established above. We construct reflection by attaining the stationary payoff. This avoids imposing extra conditions on the angles at which two trading faces meet.

\begin{lemma}\label{lem:attain}
For every $T>0$ and $\xi\in\mathcal S$, some admissible control attains $\mathsf S_T\Phi(\xi)$. The same assertion holds with terminal payoff $U\circ\mathcal W$.
\end{lemma}
\begin{proof}
The proof uses only concavity, continuity and \eqref{eq:main-boundary-comparison} of the terminal payoff, all shared by $U\circ\mathcal W$. Start with a maximizing sequence for $\Phi$. In the notation of Lemma~\ref{lem:wealth-moments}, variation of constants yields $D_T\le w_\nu(\xi)\sup_{s\le T}E_s$. Each trading direction costs a strictly positive amount at the interior marking prices. Therefore $\sum_i(L_{i,T}+M_{i,T})$ is bounded in $L^2$ uniformly in the sequence. List a countable dense set of dates in $(0,T]$ including $T$ as $(t_k)$. The vectors of four controls at these dates are bounded in the Hilbert space with squared norm $\sum_k2^{-k}\E|\cdot(t_k)|^2$. Take a weakly convergent subsequence, then convex combinations of its tails converging strongly to the same limit by the convex closure theorem. Taking a further subsequence gives almost sure convergence simultaneously at all listed dates. These deterministic mixtures are still admissible and maximizing. Note that the state equations are linear, $\mathcal W$ is concave, $U$ is increasing and concave, and the positive moments are bounded by Lemma~\ref{lem:wealth-moments}. For $p<0$ convexity of $w^p$ bounds negative moments of the mixture.

The limits on the dense set are nonnegative and nondecreasing. At every $t<T$ take their right limits, and at $T$ keep the listed terminal value. This defines adapted c\`adl\`ag controls by right continuity of the filtration. An atom at zero is included in the right limit at zero. Pathwise, the associated finite measures on $[0,T]$ converge weakly. To see this, sandwich their cumulative masses at each interior continuity date between nearby listed values and use convergence of the total mass. The solution formulas for the state use Stieltjes integrals of continuous discount factors against these measures. Note that for $S_{i,t}=\exp((\alpha_i-\Sigma_{ii}/2)t+\sigma_i\cdot B_t)$,
\[
 Y_{i,t}=S_{i,t}\left(y_i+\int_{[0,t]}S_{i,v}^{-1}\,d(L_i-M_i)_v\right).
\]
The analogous cash formula uses $e^{rt}$. Hence states converge at the common continuity dates in $(0,T)$ and at $T$. Right continuity and terminal convergence imply solvency everywhere.

Temporarily permit zero terminal liquidation wealth and extend $\Phi$ to it by zero for $p>0$ and by $-\infty$ for $p<0$. This extension follows from \eqref{eq:main-boundary-comparison}. For $p>0$ uniform integrability follows from the moment bound, and for $p<0$ the reverse Fatou inequality applies to nonpositive payoffs. The limiting expected payoff is at least the supremum in the original problem. For $p<0$ finiteness from below and \eqref{eq:main-boundary-comparison} already give admissibility. For $p>0$, mix the limit with weight $\delta$ on immediate liquidation followed by cash investment. This is admissible. On the event of zero terminal liquidation wealth for the limit the mixture has payoff at least $(\delta\,\mathcal W(\xi)e^{rT})^p/p$. Elsewhere the loss is at most $\delta$ times the limiting payoff by concavity. A positive probability of zero would thus improve on the supremum for small $\delta$, since $p<1$. This proves the lemma.
\end{proof}

\begin{lemma}\label{lem:loss}
For an admissible policy, $Z^\Phi_t=e^{-\eta t}\Phi(\Xi_t)$ is a supermartingale starting from its value before the initial trade. Equality of the terminal expectation and that value is equivalent to the following three properties almost surely.
\begin{enumerate}
\item The portfolio belongs to $\mathcal D$ for Lebesgue almost every time.
\item Continuous purchases and sales of $i$ are supported respectively at $u_i=-h_i$ and $u_i=-l_i$ in unit coordinates.
\item Every jump, including the initial transfer, preserves $H$.
\end{enumerate}
\end{lemma}
\begin{proof}
Lemma~\ref{lem:liquidation-budget} keeps the process and its left limits in $\mathcal S$ on the entire interval. Localize on compact subsets with bounded cumulative variation. It\^o's formula gives a local martingale minus an increasing process. The time loss density is $e^{-\eta t}(\eta\Phi-\mathcal G\Phi)$, strictly positive off $\mathcal D$ by \eqref{eq:strict-res} and homogeneity. The continuous order losses per dollar discounted at this same rate are $h_i\Phi_x-\Phi_{y_i}$ and $\Phi_{y_i}-l_i\Phi_x$. At a jump the loss is the discounted difference of pre- and resulting payoffs. All losses are nonnegative. By \eqref{eq:main-boundary-comparison} the stopped payoffs form a uniformly integrable family, using Lemma~\ref{lem:liquidation-budget} for negative powers and Lemma~\ref{lem:wealth-moments} for positive powers. Conditional passage to the limit gives the supermartingale property. Ordinary passage in expectations with monotone convergence of the losses gives the equivalence.
\end{proof}

We record the exact equality condition for an immediate order. Let $z=y/H(\xi)$, $q=Du(z)$ and $\xi'$ be the resulting state. If $H(\xi')=H(\xi)$, then the plane $(1,-q)/m$ supporting $H$ at $\xi$ can incur no loss. To see this, note that its evaluation can only decrease along each trading direction. Consequently every positive order uses a binding price and the plane touches at $\xi'$ too. Thus $z'=y'/H(\xi)$ is in $X(q)$, and each coordinate moves towards $P_i(q)$ without going beyond it. Conversely any such move stays in $P(q)+N_K(q)$ and costs exactly the change in unit cash dictated by the affine restriction of $u$. It therefore preserves $H$. In particular the only preserving order into $\mathcal D$ is \eqref{eq:orders}. A nonzero purchase and sale of the same stock cannot both preserve value since $h_i>l_i$.

\begin{proposition}\label{prop:reflection}
The reflected rule in Theorem~\ref{thm:policy} exists and is pathwise unique. It satisfies \eqref{eq:finite-share}.
\end{proposition}
\begin{proof}
Apply Lemma~\ref{lem:attain} and the eigenrelation on a finite horizon. The optimizer satisfies Lemma~\ref{lem:loss}. Since $\mathcal D$ is relatively closed and the paths are right continuous with left limits, both states and left limits belong to $\mathcal D$ after the initial order and before $T$, and the terminal left limit belongs to $\mathcal D$ as well. The initial order is forced. A preserving jump from $\mathcal D$ must be zero by the equality condition. It follows that there are no later jumps, including at $T$. On $\mathcal D$ the support condition for continuous orders becomes the stated threshold rule.

Consider two optimizers on the same Brownian space. Their arithmetic mean, formed by averaging the controls, is admissible and optimal by concavity. At each time their three expected discounted payoffs are equal to the initial payoff. The nonnegative pointwise Jensen difference for $\Phi$ has expectation zero. Since $\Phi=U(H)$ with $U$ strictly increasing and strictly concave, equality entails equal $H$ and equality in concavity for $H$. A supporting plane at the mean supports both states. The normalized slopes agree by \eqref{eq:cash-support}. Both unit positions are in $\overline{N_u}$, hence equal by Theorem~\ref{thm:ratio}. Applying this on a dense set and at $T$ proves indistinguishability. The state equations recover net trades, and the disjoint purchase and sale supports recover their Jordan decompositions. A longer optimizer restricts to a shorter one by the martingale property. Pasting the consistent optimizers on integer horizons gives the required infinite horizon process.

Conversely, any solvent reflected solution in $\mathcal D$ of locally finite variation satisfies the local equalities in It\^o's formula. The relative diffusion coefficient of $p Z^\Phi$ is bounded by homogeneity and compactness of the closed unit region in the positive orthant. The process is therefore a positive stochastic exponential times its initial value, with finite moments of all real orders on finite horizons, by the exponential martingale criterion. Comparison \eqref{eq:main-boundary-comparison} gives admissibility, and the martingale property gives optimality for terminal $\Phi$. This proves pathwise uniqueness among reflected rules.

Corollary~\ref{cor:stationary-boundary} gives $\mathcal W\le H\le\Lambda\mathcal W$ for $\Lambda=e^{K_1-\lambda}$. The power certainty equivalent of a positive random variable is increasing and homogeneous of degree one for either sign of $p$. Apply it to these inequalities, using the martingale identity for the reflected policy and the semigroup upper bound for arbitrary controls. This gives \eqref{eq:finite-share}.
\end{proof}

\subsection{A long horizon limit in levels}\label{sec:limit}
We prove a support property without imposing smoothness of the boundary at simultaneous contacts. It is used only for the stationary policy.

\begin{lemma}\label{lem:support}
From any state in $\mathcal D$, at every $h>0$, the law of $Y_h/H(\Xi_h)$ under reflection charges every nonempty open subset of $N_u$.
\end{lemma}
\begin{proof}
On $\overline{N_u}$ use the map $z\mapsto(\log(z_i/u(z)))_{i=1,2}$. It is injective by homogeneity and its inverse at $\ell$ is $e^\ell/H(1,e^\ell)$, with componentwise exponentiation. Both are locally Lipschitz in a neighborhood of the compact sets in question. The image of $N_u$ is open and connected, and the image of its boundary is planar Lebesgue null because the boundary is contained in four Lipschitz graphs. The log ratios $\ell_i=\log(Y_i/X)$ evolve as Brownian motion with diffusion matrix $\sigma$, constant drift $\alpha_i-r-\Sigma_{ii}/2$, and a continuous trading term of finite variation on compact time intervals. This follows from positivity of all three holdings and compactness of the path and its left limits in the positive orthant.

We use an occupation argument for the possible boundary times. After multiplication by $\sigma^{-1}$ write the log process as $Q=Q_0+B+A$, where $A$ includes the drift. It stays in a fixed ball. Stop at $\tau_k$, the earlier of $h$ and variation $k$ of $A$. For nonnegative smooth $f$ supported in a larger fixed ball, let
\[
 \psi(x)=\pi^{-1}\int_{\R^2}\log|x-y|\,f(y)\,dy .
\]
Then $\Delta\psi/2=f$, and $\sup(|\psi|+|D\psi|)$ on the state ball is bounded by $C_s\|f\|_{L^s}$ for $s>2$ by H\"older's inequality and local integrability of $|x|^{-s/(s-1)}$. It\^o's formula bounds $\E\int_0^{\tau_k} f(Q_t)\,dt$ by $C_s(2+k)\|f\|_{L^s}$. Smooth cutoffs equal to one on the compact null boundary and supported in arbitrarily small neighborhoods show that the expected boundary time is zero. Let $k$ increase and apply Fubini. For almost every deterministic $s\in(0,h)$ the position is interior almost surely.

Fix one such $s$. Until the next boundary hit there are no trades. From any interior log position, choose a polygonal path in the open connected region ending in the specified target at time $h$. Its compact image admits a positive tube radius inside the region, with the terminal ball inside the target. A Brownian motion with invertible constant diffusion and drift has positive probability of staying in this tube. Note that one may prescribe small balls for the increments at finitely many subdivision points and require the intervening independent Brownian bridges to stay close to their chords, each an event of positive probability. Conditional on the state at $s$, future increments are independent. The probability of the uncontrolled path staying inside and ending in the target is a positive measurable function of the starting point. On this event it agrees with the reflected path. Integration proves the assertion.
\end{proof}

\begin{theorem}\label{thm:converge}
Let $F$ be a positive multiple of an element of $\mathscr C$, with $pF$ comparable to $\mathcal W^p$ by fixed positive factors. Under \eqref{eq:confinement} for the stationary pair there is $a_F>0$ such that
\[
 G_t:=e^{-\eta t}\mathsf S_tF\longrightarrow a_F^p\Phi
 \quad\text{locally uniformly on }\mathcal S.
\]
\end{theorem}
\begin{proof}
Let $B_t=(pG_t)^{1/p}$. Comparison to positive multiples of $\Phi$ and the eigenrelation bound $B_t/H$ above and below by positive constants independent of $t$. In particular, after normalizing at $e_0$ the functions lie in $\mathscr C$ and the normalizing factors stay in a compact subinterval of $(0,\infty)$. Lemma~\ref{lem:payoff-class} gives subsequential compactness.

Let $m_t=\inf_{\mathcal S} B_t/H$. By homogeneity one may restrict to $H=1$. The trade to $\Pi$ preserves $H$ and can only decrease $B_t$, so the infimum is attained on the compact set $\{(u(z),z):z\in\overline{N_u}\}$. The inequality $B_t\ge m_t H$ is equivalent to $G_t\ge m_t^p\Phi$, also for $p<0$, by monotonicity of $U$. Applying $e^{-\eta h}\mathsf S_h$ gives $m_{t+h}\ge m_t$. Let us define $a_F=\lim m_t$.

Let $G$ be any subsequential limit along $t_k\to\infty$. It dominates $a_F^p\Phi$. Fix $h>0$. Continuity in Proposition~\ref{prop:cash-continuity}, applied after scalar normalization, gives $G_{t_k+h}\to e^{-\eta h}\mathsf S_hG$ locally uniformly. It follows that the latter has minimum certainty equivalent ratio $a_F$ on the same compact set. At a minimizer $\zeta$ run the stationary reflected rule. Then
\[
 a_F^p\Phi(\zeta)=e^{-\eta h}\mathsf S_hG(\zeta)
 \ge e^{-\eta h}\E_\zeta G(\Xi_h)
 \ge a_F^p e^{-\eta h}\E_\zeta\Phi(\Xi_h)=a_F^p\Phi(\zeta).
\]
The nonnegative difference $G-a_F^p\Phi$ is therefore zero at the terminal state almost surely. Lemma~\ref{lem:support}, continuity and homogeneity give equality on $\mathcal D$.

To propagate this equality take any unit point $X=(u(z),z)$ with $q=Du(z)$ and $X_*=(u(P(q)),P(q))$. On the open strict cone $G$ and $a_F^p\Phi$ agree, hence their tangent planes agree. Approach $X_*$ through that cone. By concavity and continuity of $D\Phi$ the limiting plane is an upper support for $G$ at $X_*$. Its value at $X$ is $a_F^p\Phi(X)$ since $X-X_*$ is tangent to the common plane of slope $(1,-q)/m$ on $H=1$. This gives the reverse inequality at $X$, and homogeneity covers $\mathcal S$. Every subsequential limit is thus identical, proving convergence.
\end{proof}

\begin{proof}[Proof of Theorem~\ref{thm:policy}]
Proposition~\ref{prop:reflection} gives the reflected rule, its pathwise uniqueness, the martingale property and \eqref{eq:finite-share}. Taking $F=U\circ\mathcal W$ in Theorem~\ref{thm:converge} gives \eqref{eq:long} with $\Lambda^{-1}\le a\le1$ by \eqref{eq:finite-share}. Any other normalized semigroup eigenfunction in $\mathscr C$ also satisfies the comparison of Corollary~\ref{cor:stationary-boundary}, by the same one period barrier. Its exponent coincides with $\eta$ by the growth comparison of Corollary~\ref{cor:value-growth}. Applying Theorem~\ref{thm:converge} to that eigenfunction and evaluating at $e_0$ proves uniqueness.
\end{proof}

\subsection{Convergence of holdings and cumulative orders}\label{sec:turnpike}
We prove Theorem~\ref{thm:turnpike}. Exact finite horizon optimizers exist because Lemma~\ref{lem:attain} also applies to $U\circ\mathcal W$. All controls use the same Brownian path and the same initial endowment. Use a star for the reflected process and a superscript $T$ for a family satisfying \eqref{eq:nearopt}. Let us define $G_t=e^{-\eta t}V_t$. For all $t\ge0$ there are constants independent of $t$ with
\begin{equation}\label{eq:tight-budget}
 0<c\mathcal W^p\le pG_t\le C\mathcal W^p
\end{equation}
by \eqref{eq:finite-share} and \eqref{eq:main-boundary-comparison}. We first establish convergence at a dense set of dates, then use the strictly positive cost of variation at interior marking prices to control the paths.

\medskip\noindent\emph{A strict Jensen inequality in the interior.} Fix $t>0$ and take $T>t$. By the conditional upper bound in the proof of Proposition~\ref{prop:semigroup} and by dynamic programming,
\begin{equation}\label{eq:prefix-opt}
 e^{-\eta T}\E U(\mathcal W(\Xi^T_T))
 \le e^{-\eta t}\E G_{T-t}(\Xi^T_t)\le G_T(\xi).
\end{equation}
Thus the middle expression converges to $a^p\Phi(\xi)$. The same limit holds with $\Xi^*_t$ in the middle by \eqref{eq:long}, dominated convergence using \eqref{eq:tight-budget}, and the martingale identity. The average of the two prefixes is admissible. Its expected continuation payoff is bounded above by $e^{\eta t}G_T(\xi)$. It follows from concavity that
\[
 0\le \E J_{G_{T-t}}(\Xi^T_t,\Xi^*_t)\longrightarrow0,\qquad
 J_f(X,Y)=f((X+Y)/2)-\tfrac12(f(X)+f(Y)).
\]

For any $Y$ strictly inside the no-trade cone, $J_\Phi(X,Y)=0$ implies $X=Y$. Note that strict concavity of $U$ first gives $H(X)=H(Y)$. The same supporting plane for $H$ then touches at both states. The unit position of $Y$ has interior gradient, so its fibre is a singleton by \eqref{eq:cash-orthants}. When $0<p<1$ this argument includes $X$ with $\mathcal W(X)=0$, since $\Phi,H$ extend continuously by zero and strict concavity of $U$ extends to zero.

For almost every deterministic $t>0$, $\Xi_t^*$ is in the strict cone almost surely by the occupation argument of Lemma~\ref{lem:support}. Fix any such $t$. We may restrict $\Xi_t^*$ to a compact subset of that open cone and both states to a fixed large ball with arbitrarily small loss of probability by Lemma~\ref{lem:wealth-moments}. If $p<0$, \eqref{eq:prefix-opt} and \eqref{eq:tight-budget} bound $\E\mathcal W(\Xi^T_t)^p$ uniformly for large $T$. We can therefore also require $\mathcal W(\Xi^T_t)$ to exceed a fixed small positive number. If $p>0$, convergence of $G_s$ to $a^p\Phi$ is uniform on bounded parts of the closed cone after zero extension, by \eqref{eq:tight-budget} near its boundary and compact convergence elsewhere. In either case, on the resulting compact sets, for $|X-Y|\ge\epsilon>0$ the limiting Jensen difference is bounded away from zero whenever the set of such pairs is nonempty. Uniform convergence also holds at the midpoints by convexity of the cone and concavity of $\mathcal W$. Hence the vanishing expected difference implies
\[
 \Xi_t^T\longrightarrow\Xi_t^* \quad\text{in probability}
\]
at every one of these dates.

\medskip\noindent\emph{From a dense set of dates to paths.} Choose a fixed horizon $H_0>h$ and consider $T>H_0$. Write $\Xi^T=\xi+I^T+\mathcal B^T$, with $I^T$ the continuous vector of drift and Brownian integrals and $\mathcal B^T$ the vector of cumulative trading displacements, including time zero. For $m>2$ the state moment estimate and the martingale moment inequality give
\[
 \sup_{T>H_0}\E|I_v^T-I_u^T|^m\le C_{m,H_0}|v-u|^{m/2}
       \quad(0\le u\le v\le H_0).
\]
Note that the moduli of continuity of $I^T$ tend to zero in probability uniformly in $T$ as the mesh tends to zero, by the Kolmogorov continuity estimate. For the fixed interior mark $\nu$, let
\[
 D^T=\sum_i[(h_i-\nu_i)L_i^T+(\nu_i-l_i)M_i^T].
\]
For $0<u<v$ every unit of variation costs at least $\min_i\{h_i-\nu_i,\nu_i-l_i\}>0$. Consequently
\begin{align*}
 \sup_{u\le s\le v}|\mathcal B_s^T-\mathcal B_u^T|
 &\le C(D_v^T-D_u^T)\\
 &\le C'\big(|\Xi_v^T-\Xi_u^T|+|I_v^T-I_u^T|\big),
\end{align*}
where the second line follows by applying $w_\nu$ to the state equation. Cover $[\delta,h]$ by a finite partition with endpoints among the good dates in $(\delta/2,H_0)$ and with arbitrarily small mesh. The maximum endpoint error tends to zero in probability for each fixed partition. The last display bounds the error between endpoints by a fixed multiple of that maximum and the moduli of $I^T$ and $\Xi^*$ on the partition. First take $T\to\infty$, then let the mesh decrease. Continuity of the reflected path after time zero proves uniform convergence in probability on $[\delta,h]$.

We include the recovery of individual orders since convergence of net positions alone would allow offsetting trades. For almost every $s$ the established state convergence and the higher moment bound give $\E|\Xi_s^T-\Xi_s^*|^2\to0$. Integration on $[0,H_0]$ and the martingale maximal inequality imply $\E\sup_{s\le H_0}|I_s^T-I_s^*|^2\to0$. Hence, at each positive time, both the net orders $L_i^T-M_i^T$ and $D^T$ converge in probability to their reflected counterparts. This also holds jointly on each finite set of dates.

Fix $t>0$ in the window. From any sequence of horizons take a subsequence with almost sure convergence of those net orders on a countable dense set in $(0,t]$ including $t$, and of $D_t^T$. On each path the positive variation of the limiting net order up to $t$ is the supremum of sums of positive increments over partitions from this dense set, including the increment from $0-$ where the order is zero. This follows from right continuity. Each such sum before passage to the limit is bounded by $L_{i,t}^T$. For each stock the reflected buy and sell measures are mutually singular by the distinct thresholds and the initial order rule. Thus along the subsequence
\[
 \liminf L_{i,t}^T\ge L_{i,t}^*,\qquad
 \liminf M_{i,t}^T\ge M_{i,t}^*,
\]
the latter by negative variation. Since the strictly positively weighted sum $D_t^T$ converges to $D_t^*$, each of the four components converges. This subsequence argument proves convergence in probability at every positive date. Monotonicity and continuity of the limiting controls on $[\delta,h]$ extend it to uniform convergence in probability by finite partitions. If $\xi\in\mathcal D$, the reflected initial trade vanishes. We can then use $0-$ as the first partition point in the state and order estimates, obtaining the same conclusion with $\delta=0$.

\section{Conclusion}\label{sec:conclusion}
In this paper, we have studied the long horizon portfolio choice of an agent with power utility who trades two correlated stocks with proportional transaction costs. We have constructed the optimal growth rate together with a stationary payoff. Under an interior condition that can be verified from the market parameters, we have shown that the stationary payoff has a locally Lipschitz Hessian, that the four trading thresholds are Lipschitz and analytic away from the corners, and that a unique reflected policy is optimal. The stationary payoff determines relative long horizon welfare, and finite horizon agents whose normalized utility losses vanish converge to the reflected rule in both purchases and sales on fixed time windows. Numerically, cheaper execution in one stock can change the decision to buy the other. Our analysis relies on the interior condition and on the presence of exactly two stocks. The geometry at zero holdings, rates of convergence, the convergence of the finite horizon boundaries and the extension to more than two stocks would be interesting topics for future research.

\paragraph{Data availability.} No data was used for the research described in the article.

\paragraph{Use of generative AI.} The authors used OpenAI's Codex (GPT-6.3 Astra) and Anthropic's Claude Fable 5.2 to review mathematical arguments and assist with language editing and \LaTeX{} formatting.

\clearpage
\setcounter{section}{0}
\renewcommand{\thesection}{S\arabic{section}}
\renewcommand{\theHsection}{S\arabic{section}}
\pdfbookmark[1]{Supplement}{supplement}
\null
\vskip 2em
\begin{center}
{\LARGE \vspace{-12mm}Supplement to ``Long horizon portfolio choice\\ with two illiquid stocks under CRRA utility'':\\ analyticity of the trading faces\par}
\vskip 1.5em
{\large\begin{tabular}[t]{c}Junkee Jeon\qquad Takwon Kim\qquad Jehan Oh\end{tabular}\par}
\vskip 1em
\end{center}
\par\vskip 1.5em

\noindent This supplement proves the statements of Remark~\ref{rem:analytic} of the main paper. The result is Theorem~\ref{thm:faces} below. We use the notation of the main paper. Sections, results and equations of this supplement carry the prefix S, and all other numbers refer to the main paper.

\section{A second derivative bound for a trading incentive}\label{sec:g-c11}
\begin{lemma}\label{lem:g-c11}
In the setting of Proposition~\ref{prop:onejump}, $g\in C^{1,1}_{\rm loc}(D)$.
\end{lemma}
\begin{proof}
Work on compactly nested
subrectangles of $D$. For a contact point $Q$ and a sufficiently small
ball $B_{2r}(Q)$ in the larger subrectangle, apply the inhomogeneous
Harnack inequality for strong solutions \cite[Chapter~9]{supp-GT01} to the nonnegative function $g$, with right-hand side
$\mathbf 1_N F-cg$ and operator $a:D^2+b\cdot D$. It gives
\begin{equation}\label{eq:onejump-harnack}
  \sup_{B_r(Q)}g\leq C\big(\inf_{B_r(Q)}g+r^2
        \|\mathbf 1_NF-cg\|_{L^\infty(B_{2r}(Q))}\big)\leq Cr^2.
\end{equation}
Take $z\in N$ with $d=\operatorname{dist}(z,T)$ small compared with the
distance to the outer subrectangle boundary. Using a nearest contact
point in \eqref{eq:onejump-harnack} gives $\sup_{B_{d/2}(z)}g\leq Cd^2$.
On $B_{3d/4}(z)\subset N$ the equation for $f$ gives
\[
             \sup_{B_{d/2}(z)}|D^3f|\leq C/d .
\]
In fact, subtract the tangent affine function at $z$, scale space by $d$
and divide the difference by $d^2$. The rescaled function is bounded by
the $C^{1,1}$ estimate and the forcing coming from the affine function
has uniformly bounded $C^{1,\alpha}$ norm on the rescaled ball. Interior
Schauder estimates give the displayed bound. In particular,
$|F|+d|DF|\leq C$ on $B_{d/2}(z)$. Applying the rescaled interior
$C^{2,\alpha}$ estimate to $Lg=F$ gives $|D^2g(z)|\leq C$.
Points farther from contact are covered by ordinary interior estimates.
Since $g\in W^{2,q}_{\rm loc}$ and $Dg=0$ on $T$, the level set property
gives $D^2g=0$ almost everywhere on $T$. This proves the asserted
$C^{1,1}_{\rm loc}$ bound.
\end{proof}

\section{Transfer of the threshold to a marked section}\label{sec:transfer}
At a single active endpoint, use $w,t$ and $k$ as in the proof of Theorem~\ref{thm:extension} and set $s_i=-q_i^*$. In oriented coordinates the transverse coordinate of an endpoint is
\[
 \frac{\epsilon_j t}{k(t)+s_j t}.
\]
Its derivative has absolute value $(k-tk')/(k+s_j t)^2=m/(k+s_j t)^2>0$. Thus the transverse change is locally bi-Lipschitz, and the active coordinate $\epsilon_i\beta(t)/(k(t)+s_j t)$ is a Lipschitz function of the new transverse coordinate. The contact is on the increasing side of the oriented coordinate, since the denominator is constant along the contact ray. These charts are locally invertible on the entire unit section by the formula $y=z/H(1-s\cdot z,z)$ before reflection. In the following two sections $t$ denotes the active marked coordinate.

\section{Strict positivity at the first point of contact}\label{sec:positive-source}
We return to the CRRA coefficients and use $R=1-p$ for relative risk
aversion. In the notation of Proposition~\ref{prop:onejump}, a point
$P=(t_0,y_0)$ with $t_0=\ell(y_0)\in(t_-,t_+)$ is the first point of
contact on its line. Theorem~\ref{thm:extension} and the marked section in Section~\ref{sec:transfer} give a Lipschitz graph and a $C^{2,1}$ function $f$ near each single active endpoint. All limits below are taken from $N$.

\begin{proposition}\label{prop:positive-source}
Under the regularity just established and in the setting of Proposition~\ref{prop:onejump}, suppose $f$ is the
section of a concave homogeneous $\Phi$ with $p\Phi>0$ satisfying the
trading inequalities. Use the oriented CRRA chart with active coordinate
$t=z_1$. At each first point of contact $P$ in $D$, the full Hessian
$D^2 f$ has a limit from $N$, and
\begin{equation}\label{eq:positive-source}
                 \lim_{N\ni z\to P} F(z)>0.
\end{equation}
\end{proposition}

\begin{proof}
Theorem~\ref{thm:extension} gives continuity of the Hessian, so $F$ has a finite limit $F_0$. If $F_0<0$, the equation
$Lg=\mathbf 1_NF$ near $P$ implies
$(a:D^2+b\cdot D+\min\{c,0\})g\leq0$ almost everywhere there. The
strong minimum principle applied at $P$ contradicts $P\in\partial N$.
Thus $F_0\geq0$. This reasoning applies at every first point of contact
in $D$.

\emph{A second equation for the source.}
Write $(x,Y)$ for full holdings, $w=x+s\cdot Y$,
$z=\mathsf E Y/w$ for oriented coordinates, and
$X(z)=(1-s\cdot\mathsf E z,\mathsf E z)$. Let $\epsilon=\mathsf E_{11}$
and set
\[
 d=\epsilon(\partial_{Y_1}-s_1\partial_x),\quad
 u=d\Phi=w^{p-1}g(z),\quad
 V=\sum_{j=1}^2\Sigma_{1j}Y_j\partial_{Y_j},\quad
 B_1=\alpha_1-r .
\]
These identities are used in the open cone over $N$, where all functions
are smooth. Differentiating $(\mathcal G-\eta)\Phi=0$ along $d$ gives
\begin{equation}\label{eq:positive-full}
   (\mathcal G+V+\alpha_1-\eta)u=\mathscr S,\qquad
   \mathscr S=-\epsilon s_1(V+B_1)\Phi_x .
\end{equation}
Note that $[\partial_{Y_1},\mathcal G]=(V+\alpha_1)\partial_{Y_1}$
and $[\partial_x,\mathcal G]=r\partial_x$. Each $Y_j\partial_{Y_j}$
commutes with $\mathcal G$, as is seen by expressing
$Y_iY_j\partial_{Y_iY_j}$ in terms of these commuting first derivatives.
It follows that
\begin{equation}\label{eq:positive-harmonic}
             (\mathcal G+r-\eta)\mathscr S=0.
\end{equation}
Both $u$ and $\mathscr S$ are homogeneous of degree $p-1$. Write
$S(z)=\mathscr S(X(z))$. Restricting
\eqref{eq:positive-full}--\eqref{eq:positive-harmonic} to the section
gives operators
\[
    L_1=a:D^2+b^{(1)}\cdot D+c^{(1)},\qquad
    L_2=a:D^2+b^{(2)}\cdot D+c^{(2)},\qquad
    L_1g=S,\quad L_2S=0\quad\text{in }N .
\]
Here $L_1$ and $L_2$ are defined by applying the respective full
operators to $w^{p-1}\varphi(z)$ and evaluating at $X(z)$. Their
coefficients are smooth and their principal matrices agree with $a$,
since the degree of homogeneity only affects the lower order terms.
Thus $S-F=(L_1-L)g$ on $N$. Since $g=Dg=0$ on $T$, the two sources
have the same limit at every first point of contact. In particular
$S\to F_0$ at $P$.

\emph{Consequences of a vanishing limit.}
Suppose $F_0=0$. Then
\begin{equation}\label{eq:positive-vanishing}
                      D^2g(z)\to0\qquad(N\ni z\to P).
\end{equation}
To verify this, let $\rho=\operatorname{dist}(z,T)$. The argument of
\eqref{eq:onejump-harnack} at a nearest contact point, with the
right-hand side $\mathbf 1_NF-cg$ tending uniformly to zero in shrinking
balls about $P$, gives $\sup_{B_{\rho/2}(z)}g=o(\rho^2)$. On the
rescaled half ball the functions $F(z+\rho\,\cdot)$ tend uniformly to
zero and have a common Lipschitz bound, by the interior derivative estimate for $f$ in the proof of Lemma~\ref{lem:g-c11}. Interpolation gives
convergence in $C^{0,\alpha}$ for any $\alpha<1$. Interior Schauder
estimates on the rescaled equation for $g/\rho^2$ prove
\eqref{eq:positive-vanishing}.

The identity $[d,V]=\epsilon\Sigma_{11}\partial_{Y_1}$ now gives
\begin{equation}\label{eq:positive-direction}
 \partial_tS(z)=(d\mathscr S)(X(z))
   =\big[-\epsilon s_1(V+B_1+\Sigma_{11})u_x
                 -s_1^2\Sigma_{11}\Phi_{xx}\big](X(z)).
\end{equation}
The first term tends to zero by \eqref{eq:positive-vanishing},
$g,Dg\to0$, and the homogeneous formula for $u$. Concavity and
homogeneity imply
\[
       -\Phi_{xx}\geq \frac{R\,\Phi_x^2}{p\Phi}.
\]
To see this, note that $M=-D^2\Phi$ is positive semidefinite,
$MX=R D\Phi$ and $X^TMX=Rp\Phi$ at a full state $X$. Apply
Cauchy--Schwarz for this form to $X$ and the cash direction.
The trading inequalities and Euler's identity imply $\Phi_x>0$,
also at the contact point. Hence for some $\delta>0$,
\begin{equation}\label{eq:positive-increase}
                 \partial_t S\geq\delta\qquad\text{in }N
                  \text{ near }P.
\end{equation}

In a smaller rectangle about $P$, $S^-=\max\{-S,0\}$ on $N$ extends continuously by zero to $T$, since the source has nonnegative limit at each nearby graph point.

\emph{Comparison with a power of the negative part.}
Choose a small ball $B$ about $P$ in this rectangle on which the
maximum principle holds for $L_1$. Such a ball exists for bounded
$c^{(1)}$, for example by dividing by the positive function
$2r_B^2-|z-P|^2$, whose $L_1$ image is negative for small radius $r_B$.
Take a smooth cutoff $0\leq\chi\leq1$ supported in $B$ and equal to
one near $P$. Fix $1<\theta<2$. On $E=B\cap N\cap\{S<0\}$ put $v=-S$.
There $L_2v=0$, $L_1g=-v$, and
\begin{equation}\label{eq:positive-barrier}
                    L_1(\chi^2 v^\theta)\geq-Cv^\theta .
\end{equation}
In fact the second derivatives of $v^\theta$ yield the positive term
$\theta(\theta-1)\chi^2v^{\theta-2}(Dv)^TaDv$. The terms linear in
$Dv$ are bounded by $C\chi v^{\theta-1}|Dv|$, since the principal
matrices are identical and the two drifts are bounded. Young's
inequality absorbs them into the positive term and $Cv^\theta$.
The remaining cutoff and zeroth order terms are bounded by $Cv^\theta$.
As $v$ is bounded, one can choose $\lambda>0$ so small that
\[
          L_1(g-\lambda\chi^2v^\theta)
                  \leq-v+\lambda C v^\theta\leq0\qquad\text{in }E.
\]
The boundary values are nonnegative by the continuous zero extension
of $S^-$ and the cutoff. The minimum principle gives
$g\geq\lambda\chi^2(S^-)^\theta$ on $E$.
Finally $P-he_1\in N$ and \eqref{eq:positive-increase} implies
$S(P-he_1)\leq-\delta h$ for small $h>0$. Thus
$g(P-he_1)\geq\lambda(\delta h)^\theta$, contradicting the quadratic
upper bound from $g\in C^{1,1}$ and $g(P)=Dg(P)=0$. This contradiction
proves \eqref{eq:positive-source}.
\end{proof}

\section{An analytic boundary system}
Tangential blocks in this proof are scalars written in matrix notation. Write $z=(t,y)$ with $y\in\R$ and orient the active constraint as $g=f_t\geq0$. In this section the principal matrix includes the factor $1/2$ in the generator. Write
\[
 Lf=M:D^2f+\beta\cdot Df+cf,\qquad
 M=\begin{pmatrix}a&m^T\\m&B\end{pmatrix},\qquad
 \beta=(\beta_1,\beta').
\]
The coefficients are real analytic and $M$ is symmetric and uniformly positive definite. We allow the entire tangential block $B$ to depend on $t$.

\begin{theorem}\label{thm:analytic-face}
Let $f$ be concave and $C^{2,\alpha}$ for some $0<\alpha<1$. Suppose $f$ solves $\min\{-Lf,f_t\}=0$ near a point $P$ of a Lipschitz graph $t=\ell(y)$, with $N=\{g>0\}=\{t<\ell(y)\}$ there. Write $f(t,y)=k(y)$ on the contact side and set
\[
 \mathscr R(t,y)=-B(t,y):D^2k(y)-\beta'(t,y)\cdot Dk(y)-c(t,y)k(y).
\]
If $\mathscr R_t(P)>0$, then the graph and the restrictions of $f$ to the two sides are real analytic up to the graph near $P$, with separate analytic extensions across it. In particular $f$ is locally $C^{2,1}$ there and is not $C^3$ across the graph.
\end{theorem}

For the CRRA problem the source hypothesis follows from Proposition~\ref{prop:positive-source} and Theorem~\ref{thm:extension}. Note that $g=Dg=0$ at the graph, $D^2_y f=D^2 k$ there, and thus the limit of $F$ in \eqref{eq:positive-source} is $\mathscr R_t(P)$.

\begin{proof}
In $N$, interior elliptic regularity allows differentiation of $Lf=0$. It gives
\begin{align}
 Tg&:=M:D^2g+d\cdot Dg+eg=S_*,\qquad
 d=\beta+(a_t,2m_t),\quad e=c+\partial_t\beta_1,\label{eq:face-diff}\\
 S_*&=-B_t:D_y^2 f-\partial_t\beta'\cdot D_y f-c_t f.\nonumber
\end{align}
On the contact side $S_*=\mathscr R_t$. Define the H\"older continuous function
\[
 F_*=S_*+(\operatorname{div} M-d)\cdot Dg-eg.
\]
Since $g=Dg=0$ on the contact side, including the graph, we have
\begin{equation}\label{eq:face-div}
 \operatorname{div}(M Dg)=\mathbf1_N F_*
\end{equation}
in distributions. To check this, integrate over $t<\ell(y)-\delta$ against a compactly supported test function. The boundary areas are uniformly bounded and the flux converges uniformly to zero as $\delta\downarrow0$.

Since $F_*(P)=S_*(P)>0$, locally $F_*\geq c_2>0$. On a small ball about $P$, \eqref{eq:face-div} makes $g$ the minimizer, among nonnegative functions with its own trace, of
\[
 \int\big(Du\cdot M Du+2F_*u\big).
\]
Note that with $F_*$ fixed, the first variation toward a competitor is $2\int_{\{g=0\}}F_*u\geq0$. The coefficients satisfy the hypotheses of Focardi, Gelli and Spadaro \cite[Theorem~1.1 and Section~4]{supp-FGS15}. Every rescaling at a graph point vanishes on a common open cone by Lipschitz continuity of the graph. Positive forcing gives nontrivial blowups by the standard quadratic nondegeneracy estimate in the same reference. The common zero cone excludes a nonzero quadratic polynomial as a blowup. The classification and regular point theorem therefore give a $C^{1,\delta}$ graph for some $\delta>0$.

The uniform bound for $D^2g$ in $N$ from Lemma~\ref{lem:g-c11} permits the use of boundary Schauder estimates on this graph. In fact, $g_j=\partial_j g$ has zero trace and satisfies
\[
 \operatorname{div}(M Dg_j)=
 \operatorname{div}\big(F_* e_j-(\partial_j M)Dg\big)\quad\text{in }N,
\]
where $e_j$ is the corresponding coordinate vector. The vector on the right is $C^{0,\alpha}$. The local boundary gradient estimate for divergence form equations \cite[Chapter~8]{supp-GT01} gives $g\in C^{2,\theta}$ up to the graph from $N$, for $0<\theta<\min(\alpha,\delta)$. Since $Dg=0$ along the graph, the trace of $D^2g$ annihilates tangent vectors. With $n_0$ the unit normal into $N$, \eqref{eq:face-diff} yields
\begin{equation}\label{eq:face-trace}
 D^2g\big|_{N}=\frac{S_*}{n_0^TMn_0}\,n_0\otimes n_0
 \quad\text{on the graph, as a one-sided trace}.
\end{equation}
In particular $g_{tt}>0$ there, since the normal has a nonzero $t$ component. This also proves failure of $C^3$ across the graph.

We use the partial Legendre transform of Kinderlehrer and Nirenberg \cite{supp-KN77} with a second unknown to retain the tangential Hessian in the equation. On the $N$ side introduce
\[
 q=-g_t,\qquad v(q,y)=g(t,y)+qt,\qquad
 U(q,y)=f(t,y)-t v(q,y)+\tfrac12 q t^2.
\]
By \eqref{eq:face-trace}, this maps a one-sided neighborhood to a neighborhood in $q\geq0$, with inverse $t=t(q,y)$ of class $C^{1,\theta}$. Differentiation gives
\[
 v_q=t,\qquad D_y v=D_y g,\qquad
 U_q=-\tfrac12 t^2,\qquad D_y U=D_y f-tD_y v.
\]
Thus $v,U$ are $C^{2,\theta}$ on the closed half ball. Writing $V=D_y v_q$ and $w=v_{qq}=-1/g_{tt}<0$, we have
\begin{align*}
 g_{tt}&=-1/w,& D_y g_t&=V/w,&
 D_y^2g&=D_y^2v-V\otimes V/w,\\
 f_{tt}&=-q,& D_y f_t&=D_y v,&
 D_y^2f&=D_y^2U+tD_y^2v.
\end{align*}
All derivatives on the left are in the original coordinates. Note that the companion $U$ removes third derivatives of $v$ from the transformed system.

Substitute these identities into $Tg-S_*=0$ and $Lf=0$, adding $U_{qq}+tv_{qq}=0$ to the second equation. With $t=v_q$ and all original coefficients evaluated at $(t,y)$, the equations are
\begin{align*}
 0={}&B:D_y^2v-\frac{a-2m\cdot V+V^TBV}{w}
 +B_t:(D_y^2U+tD_y^2v)+d\cdot(-q,D_y v)+e(v-qt)\\
 &\quad+\partial_t\beta'\cdot(D_yU+tD_yv)+c_t(U+tv-\tfrac12 qt^2),\\
 0={}&U_{qq}+tv_{qq}+B:(D_y^2U+tD_y^2v)-aq+2m\cdot D_yv\\
 &\quad+\beta_1(v-qt)+\beta'\cdot(D_yU+tD_yv)+c(U+tv-\tfrac12 qt^2).
\end{align*}
On $q=0$ the boundary conditions are $v=0$ and $U_q+v_q^2/2=0$. The equations and boundary conditions are analytic in their arguments near the solution jets.

Freeze the linearization at a point and use variations $\varphi=\delta v$, $\chi=\delta U+t\delta v$, with $t$ now frozen. The second principal equation is $\chi_{qq}+B:D_y^2\chi=0$. The first is $\mathcal B:D^2\varphi+B_t:D_y^2\chi=0$, where
\[
 \mathcal B=\begin{pmatrix}
 (a-2m\cdot V+V^TBV)/w^2 &(m-BV)^T/w\\
 (m-BV)/w &B
 \end{pmatrix}.
\]
Its Schur complement is $(a-m^TB^{-1}m)/w^2>0$. Thus the principal determinant is the product of two positive definite quadratic forms, giving proper ellipticity. The principal boundary conditions are $\varphi=0$, $\partial_q\chi=0$. For each nonzero tangential frequency the decaying mode for $\chi$ vanishes by the Neumann condition. The remaining decaying mode for $\varphi$ vanishes by the Dirichlet condition. This proves the complementing condition. The coefficients remain analytic in a neighborhood of the solution jets because $w$ is strictly negative there and the change of coordinates is locally invertible. Both unknowns have $C^{2,\theta}$ regularity up to the flat boundary, and the two linearized boundary operators have independent leading traces in the frozen variables.

Morrey's analytic boundary theorem \cite[Theorem~6.7.6$'$]{supp-Morrey66} now applies with both unknowns of order two and boundary operators of orders zero and one. Hence $v,U$ extend analytically across $q=0$. The face $t=v_q(0,y)$ is analytic. Inverting $t=v_q(q,y)$ gives an analytic continuation of $f=U+tv-qt^2/2$ from $N$. The contact profile is $k(y)=U(0,y)$, also analytic. Since the traces of the two Hessians agree, their locally bounded one-sided derivatives give a locally Lipschitz Hessian across the face. For instance, in the distributional derivative of the Hessian the interface terms cancel.
\end{proof}

\section{Returning to portfolio coordinates}
\begin{theorem}\label{thm:faces}
Suppose that \eqref{eq:confinement} holds. The four open faces of $\partial N_u$ are real analytic. At each such face $\Phi$ has separate analytic extensions from the two sides and fails to be $C^3$ across it. In particular, no neighborhood of a vertex enjoys $C^3$ regularity.
\end{theorem}
\begin{proof}
For the CRRA problem the marked graph is Lipschitz by Section~\ref{sec:transfer}, the Hessian is Lipschitz by Theorem~\ref{thm:extension} and the strict source is provided by Proposition~\ref{prop:positive-source}. The change of section from a marked face to $H=1$ is analytic on the face by the analytic contact profile and $p f>0$. Its transverse derivative is nonzero by the formula in Section~\ref{sec:transfer}. Thus the unit thresholds are analytic along the corresponding open faces. A $C^3$ continuation of $\Phi$ through such a face would restrict to a $C^3$ marked section, contrary to \eqref{eq:face-trace}. The homeomorphism of Theorem~\ref{thm:ratio} identifies open faces with open edges and their endpoints with the four distinct vertices. In particular no neighborhood of a vertex enjoys $C^3$ regularity.
\end{proof}

\end{document}